\documentclass[11pt]{article}
\usepackage[letterpaper,left=1.12in,right=1.12in,top=1.00in,bottom=1.05in]{geometry}
\usepackage{amsmath,amssymb,amsthm,mathtools}
\usepackage{microtype}
\usepackage[hidelinks]{hyperref}
\usepackage{cite}
\usepackage{xcolor}
\hypersetup{colorlinks=true,linkcolor=blue,filecolor=blue,urlcolor=blue,citecolor=cyan}
\allowdisplaybreaks
\numberwithin{equation}{section}
\newcommand{\Prob}{\mathbb P}
\newcommand{\B}{\mathcal B}
\newcommand{\A}{\mathcal A}
\newcommand{\W}{\mathcal W}
\newcommand{\abs}[1]{\lvert#1\rvert}
\newtheorem{theorem}{Theorem}[section]
\newtheorem{lemma}{Lemma}[section]
\newtheorem{proposition}{Proposition}[section]
\newtheorem{conjecture}{Conjecture}[section]
\newtheorem{corollary}{Corollary}[section]
\newtheorem{claim}{Claim}[section]

\title{Expansion between middle layers, maximum antichains, and largest families without long chains in the random Boolean lattice}

\author{Jiabao Yang\footnote{Email: jbyang1215@nju.edu.cn}\\
\small{School of Mathematics, Nanjing University, Nanjing 210093, P.R. China}}

\date{}
\begin{document}
\maketitle
\begin{abstract}
Let $(\mathcal{B}_n)_p$ be the family obtained by choosing each subset of $[n]$ independently with probability $p$. 
We prove three conjectures of Balogh and Krueger. 
For odd $n$, we first extend their expansion bound between the two middle layers of $\mathcal{B}_n$ from $\ell\in\{1,2\}$ to every fixed integer $\ell\ge1$, where $\ell$ is the lower bound on the size of the families under consideration. 
We also prove that the condition $p>1-2^{-2/\ell}$ is best possible. 
The proof combines their strong container lemma and their estimate for small families with a lower bound on the number of chosen vertices in a minimal vertex cover.
This expansion bound yields a structural description of maximum antichains in $(\mathcal{B}_n)_p$. 
In particular, for every fixed $p\in(0,1)$, with high probability there is a middle layer such that every maximum antichain is contained in that layer and its two adjacent layers.
Finally, for every fixed integer $\ell\ge2$ and $p\in(3/4,1]$, we prove that, with high probability, the largest subset of $(\mathcal{B}_n)_p$ containing no $\ell$-chain is the largest $\ell-1$ consecutive layers.
For $p<1$, this maximum family is unique with high probability. To prove this result, we establish normalized matching between adjacent layers in every fixed interval about the middle.
\end{abstract}

\medskip
\noindent\textbf{Keywords.} Graph container method, random Boolean lattice, maximum antichain, forbidden chain, normalized matching.

\medskip
\noindent\textbf{2020 Mathematics Subject Classification:} 05D40, 05D05, 60C05.

\section{Introduction}

An \emph{antichain} in a partially ordered set (or poset) $P$ is a collection of pairwise incomparable elements.
The \emph{width} $w(P)$ of a finite poset $P$ is the maximum size of an antichain in $P$. An antichain of size $w(P)$ is called a \emph{maximum antichain}.
A \emph{chain} in $P$ is a collection of pairwise comparable elements.
For a positive integer $n$, let $[n]=\{1,\ldots,n\}$.
The Boolean lattice $\B_n$ consists of all subsets of $[n]$, ordered by inclusion. 
For $0\le r\le n$, its $r$th \emph{layer} is $\mathcal L_r=\binom{[n]}r$, the family of all subsets of $[n]$ of size $r$. 
Clearly, each layer is an antichain. 
Sperner \cite{Sperner} proved in 1928 that $w(\B_n)=\binom n{\lfloor n/2\rfloor}$, 
with the maximum attained by a middle layer, namely $\mathcal L_{\lfloor n/2\rfloor}$ or $\mathcal L_{\lceil n/2\rceil}$. 

For a set $A$ and $p\in[0,1]$, let $A_p$ denote the random subset obtained by choosing each element of $A$ independently with probability $p$. 
Both $A=A(n)$ and $p=p(n)$ may depend on $n$. 
When $A$ is a partially ordered set, $A_p$ carries the order inherited from $A$. 
In particular, $(\B_n)_p$ is a random induced subposet of $\B_n$. 
A property $\mathcal{P}$ holds \emph{with high probability} (w.h.p.) if its probability tends to $1$ as $n\to\infty$.

We study the width of $(\B_n)_p$ and the structure of its maximum antichains. 
Answering a question of Erd\H{o}s, 
R\'enyi \cite{Renyi} determined the threshold for $(\B_n)_p$ to contain two distinct comparable sets, or equivalently, for its width to be smaller than its size. 
Kohayakawa and Kreuter \cite{KK} determined the limiting behavior of $w((\B_n)_p)/\abs{(\B_n)_p}$ in the range where the width is comparable with the size of the random family. 
When this limit lies strictly between $0$ and $1$, they also found an antichain of asymptotically maximum size, that is, of size $(1-o(1))w((\B_n)_p)$, in consecutive layers centered at the middle. 
Osthus \cite{Osthus} extended the study to the regime where $w((\B_n)_p)/|(\B_n)_p|\to0$ and obtained upper and lower bounds involving consecutive layers around the middle. In particular, he proved that $w((\B_n)_p)=(1+o(1))p\binom n{\lfloor n/2\rfloor}$ w.h.p. when $pn/\log n\to\infty$, and asked whether the condition could be weakened to $pn\to\infty$.

Balogh, Mycroft, and Treglown \cite{BMT}, and independently Collares Neto and Morris \cite{CM}, answered this question affirmatively. The former used graph containers constructed in two stages, while the latter applied the hypergraph container method. In particular, their results imply the following theorem.

\begin{theorem}[Balogh, Mycroft, and Treglown \cite{BMT}, Collares Neto and Morris \cite{CM}]\label{thm:random-width}
Let $p=p(n)\in[0,1]$ satisfy $pn\to\infty$. Then, with high probability,
\[
w((\B_n)_p)=(1+o(1))p\binom n{\lfloor n/2\rfloor}.
\]
\end{theorem}

The condition in Theorem \ref{thm:random-width} is best possible. 
Indeed, for $p=C/n$ with fixed $C>0$, Osthus \cite{Osthus} proved that the width is at least $(1+e^{-C/2}+o(1))p\binom n{\lfloor n/2\rfloor}$ w.h.p. 
Balogh, Mycroft, and Treglown \cite{BMT} also treated smaller polynomial densities. 
For a fixed integer $r\ge2$, their upper bounds, together with the lower bounds of Osthus \cite{Osthus}, imply that $w((\B_n)_p)=(r+o(1))p\binom n{\lfloor n/2\rfloor}$ w.h.p. whenever $n^{-r}\ll p\ll n^{-(r-1)}$. 
Collares Neto and Morris \cite{CM} further proved that, for fixed $r\ge2$ and $pn\to\infty$, the largest subfamily containing no chain of $r$ distinct sets has size $(r-1+o(1))p\binom n{\lfloor n/2\rfloor}$ w.h.p.

A natural question is when the width of $X=(\B_n)_p$ equals the number of sets of $X$ in a middle layer.
Hamm and Kahn \cite{HK} proved that there is a constant $\delta>0$ such that, for every fixed $p\in(1-\delta,1]$, the following equality holds w.h.p.
\[
w(X)=\max\bigl\{\abs{X\cap\mathcal L_{\lfloor n/2\rfloor}},\abs{X\cap\mathcal L_{\lceil n/2\rceil}}\bigr\}.
\]
Later, Balogh and Krueger \cite{BK} proved the following stronger result for every fixed $p>3/4$. They also showed that the constant $3/4$ is best possible.

\begin{theorem}[Balogh and Krueger, {\cite[Theorem 1]{BK}}]\label{thm:BK-sperner}
Fix $p\in(3/4,1]$ and let $X=(\B_n)_p$. With high probability, every maximum antichain in $X$ is $X\cap\mathcal L_k$ for some $k\in\{\lfloor n/2\rfloor,\lceil n/2\rceil\}$.
\end{theorem}

They also described all maximum antichains for every fixed $p\in(1/2,1)$. 
To state their more general result, we recall their definition of a nearly isolated set. 
Let $X=(\B_n)_p$. We call a set $v\in X\cap\mathcal L_r$ \emph{nearly isolated} if either $r>n/2$ and at most one member of $X\cap\mathcal L_{r-1}$ is contained in $v$, or $r<n/2$ and at most one member of $X\cap\mathcal L_{r+1}$ contains $v$.

\begin{theorem}[Balogh and Krueger, {\cite[Theorem 2]{BK}}]\label{thm:BK-nearly-isolated}
Fix $p\in(1/2,1)$ and let $X=(\B_n)_p$. With high probability, there exists $k\in\{\lfloor n/2\rfloor,\lceil n/2\rceil\}$ such that every maximum antichain $\mathcal F$ in $X$ satisfies $\mathcal F\subseteq\mathcal L_{k-1}\cup\mathcal L_k\cup\mathcal L_{k+1}$, and every member of $\mathcal F\setminus\mathcal L_k$ is nearly isolated.
\end{theorem}

The middle layer in Theorem \ref{thm:BK-nearly-isolated} is common to all maximum antichains. 
The endpoint $p=1$ is excluded from this formulation because, when $n$ is odd, both full middle layers are maximum antichains. 
The proofs of Theorems \ref{thm:BK-sperner} and \ref{thm:BK-nearly-isolated} use Sapozhenko's graph container method \cite{Sapozhenko}.

To describe the expansion problem underlying these results, we first introduce some notation.
For a graph $G$ and $A\subseteq V(G)$, let $N_G(A)$ be the set of vertices adjacent to at least one member of $A$. We write $N_G(v)=N_G(\{v\})$ and omit the subscript when the graph is clear. If $G$ is bipartite and $A$ is contained in one part, then its neighborhood $N(A)$ is contained in the other part. Such a family $A$ is \emph{closed} if every vertex $v$ in the same part with $N(v)\subseteq N(A)$ belongs to $A$. A nonempty family $A$ contained in one part is \emph{2-linked} if the subgraph of $G$ induced by $A\cup N(A)$ is connected.
For a positive integer $k$, let $M$ be the bipartite graph with parts $L_k=\binom{[2k-1]}k$ and $L_{k-1}=\binom{[2k-1]}{k-1}$, 
where two vertices are adjacent if one contains the other. 
The notation $L_k,L_{k-1}$ is reserved for these two layers, whereas $\mathcal L_r$ denotes a layer of $\B_n$.
Clearly, every vertex of $M$ has degree $k$.

Theorems \ref{thm:BK-sperner} and \ref{thm:BK-nearly-isolated} follow from the following expansion theorem of Balogh and Krueger \cite{BK}.

\begin{theorem}[Balogh and Krueger {\cite[Theorem 3]{BK}}]\label{thm:BK-expansion}
Fix $\ell\in\{1,2\}$ and $p\in(1-2^{-2/\ell},1]$. There is a constant $c=c(p,\ell)>0$ such that, for $X=V(M)_p$, the following holds with probability $1-o(1/k)$. Every closed, 2-linked family $A\subseteq L_k$ or $A\subseteq L_{k-1}$ with $\abs A\ge\ell$ and $\abs{N(A)}\ge(1+1/(2k))\abs A$ satisfies
\[
\abs{N(A)\cap X}-\abs{A\cap X}\ge c\bigl(\abs{N(A)}-\abs A\bigr).
\]
\end{theorem}

Immediately after their Theorem 3, Balogh and Krueger conjectured that the same expansion bound holds for every fixed $\ell$.

\begin{conjecture}[Balogh and Krueger \cite{BK}]\label{conj:expansion}
The conclusion of Theorem \ref{thm:BK-expansion} holds for every fixed integer $\ell\ge1$.
\end{conjecture}

Our main result confirms Conjecture \ref{conj:expansion}, as follows.

\begin{theorem}\label{thm:main}
Fix an integer $\ell\ge1$ and $p\in(1-2^{-2/\ell},1]$. 
There is a constant $c=c(p,\ell)>0$ such that, for $X=V(M)_p$, the following holds with probability $1-o(1/k)$. Every closed, 2-linked family $A\subseteq L_k$ or $A\subseteq L_{k-1}$ with $\abs A\ge\ell$ and $\abs{N(A)}\ge(1+1/(2k))\abs A$ satisfies
\begin{equation}\label{eq:expansion}
\abs{N(A)\cap X}-\abs{A\cap X}\ge c\bigl(\abs{N(A)}-\abs A\bigr).
\end{equation}
\end{theorem}

We also prove that the condition $p>1-2^{-2/\ell}$ is best possible.

\begin{theorem}\label{thm:sharp}
Fix an integer $\ell\ge1$ and $0<p\le1-2^{-2/\ell}$. 
For every fixed $c>0$ and $X=V(M)_p$, with high probability there is a closed, 2-linked family $A\subseteq L_k$ with $\abs A=\ell$ and $\abs{N(A)}\ge(1+1/(2k))\abs A$ for which \eqref{eq:expansion} fails. If $p<1-2^{-2/\ell}$, such a family can be chosen with $A\subseteq X$ and $N(A)\cap X=\varnothing$.
\end{theorem}

Theorem \ref{thm:main} also determines the structure of maximum antichains. 
The \emph{inclusion graph} between families in two distinct layers has those families as its parts, with two vertices adjacent when one contains the other. 
For $A\subseteq\mathcal L_r$, define its \emph{lower shadow} $\partial_*A$ and \emph{upper shadow} $\partial^*A$ by
\[
\begin{aligned}
\partial_*A&=\{u\subseteq[n]:|u|=r-1,\ u\subseteq v\text{ for some }v\in A\},\\
\partial^*A&=\{u\subseteq[n]:|u|=r+1,\ v\subseteq u\text{ for some }v\in A\}.
\end{aligned}
\]
When $r>n/2$, let $\partial A=\partial_*A$, and when $r<n/2$, let $\partial A=\partial^*A$. Thus $\partial A$ is the shadow toward the middle layers. We do not use $\partial A$ when $r=n/2$.
For $r\ne n/2$, define the \emph{closure} of $A\subseteq\mathcal L_r$ by
\[
[A]=\{v\in\mathcal L_r:\partial\{v\}\subseteq\partial A\}.
\]
Then $A$ is closed if $[A]=A$. 
Closedness and the 2-linked property are understood in the inclusion graph between $\mathcal L_r$ and the adjacent layer toward the middle. A \emph{2-linked component} of a family is a maximal 2-linked subfamily of that family.
Following Balogh and Krueger~\cite{BK}, for any $X\subseteq\B_n$, a \emph{defect} in $X$ is a nonempty closed, 2-linked family $A\subseteq\mathcal L_r\cap X$, where $r\ne n/2$, such that $\abs{\partial A\cap X}\le\abs A$. Its size is $\abs A$.

Balogh and Krueger~\cite{BK} proposed the following extension of Theorem \ref{thm:BK-nearly-isolated}.

\begin{conjecture}[Balogh and Krueger, {\cite[Conjecture 1]{BK}}]\label{conj:structure}
Fix an integer $\ell\ge1$ and $p\in(1-2^{-2/\ell},1)$. 
For $X=(\B_n)_p$, with high probability there exists $k\in\{\lfloor n/2\rfloor,\lceil n/2\rceil\}$ such that every maximum antichain in $X$ consists of members of $X\cap\mathcal L_k$ together with defects of size less than $\ell$ in $\mathcal L_{k-1}\cup\mathcal L_{k+1}$.
\end{conjecture}

Balogh and Krueger noted in \cite{BK} that they had work in preparation on Conjecture \ref{conj:structure}.
As an application of Theorem \ref{thm:main}, we prove the following result, which confirms Conjecture \ref{conj:structure}. 

\begin{theorem}\label{thm:structure}
Fix an integer $\ell\ge1$ and $p\in(1-2^{-2/\ell},1)$. For $X=(\B_n)_p$, with high probability there exists $k\in\{\lfloor n/2\rfloor,\lceil n/2\rceil\}$ such that every maximum antichain $\mathcal F$ in $X$ satisfies $\mathcal F\subseteq\mathcal L_{k-1}\cup\mathcal L_k\cup\mathcal L_{k+1}$, and every 2-linked component of each of $\mathcal F\cap\mathcal L_{k-1}$ and $\mathcal F\cap\mathcal L_{k+1}$ is a defect of size less than $\ell$.
\end{theorem}

Theorem \ref{thm:structure} extends the earlier results for $\ell=1$ and $\ell=2$.
When $\ell=1$, no nonempty defect is allowed, so every maximum antichain equals $X\cap\mathcal L_k$. 
This recovers Theorem \ref{thm:BK-sperner} for $p<1$. Its case $p=1$ follows from the equality case of Sperner's theorem.
When $\ell=2$, each defect is a singleton with at most one neighbor in $X\cap\mathcal L_k$, as in Theorem \ref{thm:BK-nearly-isolated}. 

\begin{corollary}\label{cor:three-layers}
Fix $p\in(0,1)$. With high probability, there exists a middle layer such that every maximum antichain in $(\B_n)_p$ is contained in that layer and its two adjacent layers.
\end{corollary}

Balogh and Krueger \cite{BK} also proposed the following conjecture, which allows $p$ to depend on $n$.

\begin{conjecture}[Balogh and Krueger, {\cite[Conjecture 2]{BK}}]\label{conj:three-layers}
If $p=p(n)\in[0,1]$ satisfies $pn\to\infty$, then, with high probability, every maximum antichain in $(\B_n)_p$ is contained in three consecutive layers.
\end{conjecture}

Thus Corollary \ref{cor:three-layers} confirms Conjecture \ref{conj:three-layers} for every fixed $p\in(0,1)$, but does not address the case $p\to0$.

We finally consider families containing no long chain. 
An $\ell$-chain is a sequence of distinct sets $A_1\subsetneq\cdots\subsetneq A_\ell$. 
Erd\H{o}s \cite{Erdos} extended Sperner's theorem by showing that the largest family in $\B_n$ containing no $\ell$-chain has size equal to the sum of the $\ell-1$ largest binomial coefficients. 
As noted above, Collares Neto and Morris \cite{CM} established the corresponding asymptotic result for $(\B_n)_p$ when $pn\to\infty$. 
Balogh and Krueger \cite{BK} proposed the following exact form.

\begin{conjecture}[Balogh and Krueger, {\cite[Conjecture 3]{BK}}]\label{conj:chain-free}
Fix an integer $\ell\ge2$ and $p>3/4$. With high probability, 
the largest subfamily of $(\B_n)_p$ containing no $\ell$-chain is the largest $\ell-1$ consecutive layers.
\end{conjecture}

Balogh and Krueger \cite[Section 7]{BK} localized maximum families containing no $\ell$-chain to a fixed number of middle layers and settled the case $\ell=3$ when $n$ is odd. 
The next theorem proves the conjecture for every fixed $\ell\ge2$ and, for $p<1$, also establishes uniqueness.

\begin{theorem}\label{thm:chain-free}
Fix an integer $\ell\ge2$ and $p\in(3/4,1]$, and let $X=(\B_n)_p$. With high probability, the maximum cardinality of a family $\mathcal F\subseteq X$ containing no $\ell$-chain is
\[
\max_{0\le a\le n-\ell+2}\sum_{j=a}^{a+\ell-2}\abs{X\cap\mathcal L_j}.
\]
If $p<1$, then, with high probability, there is a unique maximum family, and it is $X\cap\bigcup_{j=a}^{a+\ell-2}\mathcal L_j$ for an index $a$ attaining this maximum.
\end{theorem}

In Section \ref{sec:chains}, we state a normalized matching property for adjacent layers near the middle (Theorem \ref{thm:normal-matching}) and use it to prove Theorem \ref{thm:chain-free}. This property, defined in that section, allows us to construct a random chain whose member in each layer is uniformly distributed. 

\medskip\noindent\textbf{Proof outline.}
The proof of Theorem \ref{thm:main} proceeds in two steps. For small families, the estimate of Balogh and Krueger \cite[Lemma 7]{BK} already applies to every fixed $\ell$ when $\ell\le\abs{A}\le(\log k)^8$. For larger families, we use their strong container lemma \cite[Lemma 3]{BK} to choose $A\subseteq S$ and $F\subseteq N(A)$ such that $\abs{S}-\abs{F}$ is small and $\abs{S\cap X}$ and $\abs{F\cap X}$ are close to their means. Closedness of $A$ implies that $(S\setminus A)\cup(N(A)\setminus F)$ is a minimal vertex cover of the bipartite graph with parts $S$ and $L_{k-1}\setminus F$ and all edges of $M$ between them. To use this observation, we prove a lower bound on the number of retained vertices that holds for every minimal vertex cover above a prescribed size. We consider a maximum matching and use its edges when the matching is large. Otherwise, we count the minimal vertex covers. Combining this bound with the container estimates proves the required expansion for large families at every fixed $p>0$. The restriction $p>1-2^{-2/\ell}$ is therefore needed only for small families.

To prove Theorem \ref{thm:structure}, we first bound the total size of small defects and compare the members removed from two consecutive layers with the sets that can replace them in the next lower layer. 
When $n$ is odd, this argument gives a middle layer for each maximum antichain. 
We then reveal $X$ in two steps to show that the same middle layer works for all of them.

The proof of Theorem \ref{thm:chain-free} starts from the observation of Balogh and Krueger \cite[Section 7]{BK} that every maximum family containing no $\ell$-chain is contained in a fixed number of layers about the middle. Within this interval, we establish normalized matching between adjacent layers and construct a random chain that is uniform in each layer. Such a chain meets a family containing no $\ell$-chain in at most $\ell-1$ sets. Taking expectations yields an inequality that bounds the size of the family by the sum of the $\ell-1$ largest layer sizes. For $p<1$, concentration and a bound on binomial point probabilities show that the layers in this interval have distinct sizes and that the $\ell-1$ largest have consecutive indices, with high probability. The equality conditions then imply uniqueness.

\medskip\noindent\textbf{Organization of the paper.}
In Section \ref{sec:tools}, we present the preliminary results. 
In Section \ref{sec:proof}, we prove Theorems \ref{thm:main} and \ref{thm:sharp}. 
In Section \ref{sec:structure}, we establish Theorem \ref{thm:structure}. 
In Sections \ref{sec:chains} and \ref{sec:normal-proof}, we prove Theorems \ref{thm:chain-free} and \ref{thm:normal-matching}, respectively.

\section{Preliminaries}\label{sec:tools}

All logarithms are natural. Limits are taken as the size of the ground set tends to infinity, while $p$ and $\ell$ remain fixed unless stated otherwise. 
For an integer $r\ge1$ and a real number $z\ge r$, let $\binom zr=z(z-1)\cdots(z-r+1)/r!$. 
We use the following form of the Kruskal--Katona theorem, due to Lov\'asz.

\begin{theorem}[Kruskal \cite{Kruskal}, Katona \cite{Katona}, Lov\'asz {\cite[Problem 13.31(b)]{Lovasz}}]\label{thm:shadow}
Let $n\ge r\ge1$ be integers and let $\mathcal F\subseteq\binom{[n]}r$ have size $\binom zr$ for some real $z\ge r$. 
Then $\abs{\partial_*\mathcal F}\ge\binom z{r-1}$.
\end{theorem}

For an integer $m\ge0$ and $q\in[0,1]$, $\operatorname{Bin}(m,q)$ denotes the distribution of the number of successes in $m$ independent trials, each with success probability $q$. 
We use the following consequence of the Chernoff bound.

\begin{theorem}[Chernoff {\cite[Theorem 2.1 and Corollary 2.3]{JLR}}]\label{thm:chernoff}
Let $m\ge0$ be an integer and let $q\in[0,1]$. 
If $Z$ has distribution $\operatorname{Bin}(m,q)$, then $\Prob(Z<mq/2)\le\exp(-mq/8)$. 
Moreover, for every $\delta\in(0,1]$, $\Prob\bigl(\abs{Z-mq}>\delta mq\bigr)\le2\exp(-\delta^2mq/3)$.
\end{theorem}

We also need the following consequence of Theorem \ref{thm:shadow}, due to Balogh and Krueger~\cite{BK}.

\begin{theorem}[Balogh and Krueger, {\cite[Lemma 1]{BK}}]\label{thm:log-expansion}
For every nonempty $A\subseteq L_k$, if $a=\abs A$, then
\[
\abs{N(A)}-a\ge\frac ak\log\frac{\binom{2k-1}k}{a}.
\]
\end{theorem}

For a positive integer $t$, let $\A_t$ be the collection of 2-linked families $A\subseteq L_k$ with $\abs{N(A)}-\abs{A}=t$ and $t\ge\abs{A}/(2k)$. 
The next two results are due to Balogh and Krueger~\cite{BK}.

\begin{theorem}[Balogh and Krueger, strong container lemma {\cite[Lemma 3]{BK}}]\label{thm:containers}
Fix constants $p\in(0,1)$ and $\varepsilon>0$, and let $X=V(M)_p$.
For all sufficiently large $k$ and every integer $t\ge k(\log k)^7$, there is a family $\W_t$ of pairs $(S,F)$ with $S\subseteq L_k$, $F\subseteq L_{k-1}$, and $\abs{\W_t}\le2^{\varepsilon t}$, 
such that the following event has probability at least $1-\exp(-k/\varepsilon)$: for every $A\in\A_t$, there exists $(S,F)\in\W_t$ satisfying
\begin{gather*}
A\subseteq S,\quad F\subseteq N(A),\quad \abs S\le\abs F+\varepsilon t,\\
\bigl|\abs{S\cap X}-p\abs S\bigr|\le\varepsilon t,
\quad \text{and} \quad
\bigl|\abs{F\cap X}-p\abs F\bigr|\le\varepsilon t.  
\end{gather*}
\end{theorem}

\begin{theorem}[Balogh and Krueger, {\cite[Lemma 7]{BK}}]\label{thm:small}
Fix an integer $\ell\ge1$ and $p\in(1-2^{-2/\ell},1)$, and let $X=V(M)_p$. 
There exists $c_0=c_0(p,\ell)>0$ such that, with probability $1-o(1/k)$, every closed, 2-linked family $A\subseteq L_k$ with $\ell\le\abs A\le(\log k)^8$ satisfies
\[
\abs{N(A)\cap X}-\abs{A\cap X}\ge c_0\bigl(\abs{N(A)}-\abs A\bigr).
\]
\end{theorem}

A \emph{vertex cover} of a graph $H$ is a subset of $V(H)$ meeting every edge. 
It is \emph{minimal} if none of its proper subsets is a vertex cover. 
A \emph{matching} in a graph $H$ is a subset of $E(H)$ in which no two distinct edges share an endpoint. 
A \emph{maximum matching} in $H$ is a matching with the largest possible number of edges.

\begin{lemma}\label{lem:cover}
Let $H$ be a finite simple graph, let $p\in(0,1)$ and $R>0$, and let $Y=V(H)_p$. 
With probability at least $1-\exp(-p^3R/256)$, 
every minimal vertex cover $C$ of $H$ with $\abs C\ge R$ satisfies $\abs{C\cap Y}\ge p^3R/64$.
\end{lemma}

\begin{proof}
We choose a maximum matching of $H$, and let $m$ be its number of edges and $U$ its set of endpoints. 
Then $\abs U=2m$. 
Moreover, $V(H)\setminus U$ is independent.
We consider two cases according to the value of $m$.

\medskip
\noindent\textit{Case 1.} $m\ge pR/32$.
\medskip

Let $Z$ count the matching edges whose two endpoints belong to $Y$. 
Each edge has this property with probability $p^2$, and these events are independent because the edges have disjoint endpoints. Thus $Z\sim\operatorname{Bin}(m,p^2)$. Every vertex cover $C$ contains an endpoint of each edge counted by $Z$. 
These endpoints are distinct and belong to $Y$, so $\abs{C\cap Y}\ge Z$ for all vertex covers $C$.

The assumption $m\ge pR/32$ implies $p^3R/64\le p^2m/2$. Therefore, by Theorem \ref{thm:chernoff},
\[
\Prob(Z<p^3R/64)\le\Prob(Z<p^2m/2)\le e^{-p^2m/8}\le e^{-p^3R/256}.
\]
Consequently, with probability at least $1-\exp(-p^3R/256)$, every vertex cover $C$ satisfies $\abs{C\cap Y}\ge p^3R/64$. 
This proves the assertion in this case.

\medskip
\noindent\textit{Case 2.} $m<pR/32$.
\medskip

We claim that every minimal vertex cover $C$ satisfies
\begin{equation}\label{eq:cover-determined}
C\setminus U=N_H(U\setminus C)\setminus U.
\end{equation}
Let $v\in N_H(U\setminus C)\setminus U$. Then $v\notin U$ and $v$ has a neighbor $u\in U\setminus C$. Since $C$ covers the edge $uv$ and $u\notin C$, we must have $v\in C$. Thus $v\in C\setminus U$.
Conversely, let $v\in C\setminus U$.
If every neighbor of $v$ belonged to $C$, then $C\setminus\{v\}$ would still be a vertex cover.
By the minimality of $C$, this is impossible. Thus $v$ has a neighbor $w\notin C$.
Since $v\notin U$ and $V(H)\setminus U$ is independent, we have $w\in U$. Therefore $w\in U\setminus C$, which implies $v\in N_H(U\setminus C)\setminus U$.
This proves the claim.

It follows from \eqref{eq:cover-determined} that every minimal vertex cover $C$ is uniquely determined by $C\cap U$. Since $\abs U=2m$, there are at most $2^{2m}=4^m$ minimal vertex covers.
Fix such a cover $C$ with $\abs C\ge R$. Each vertex of $C$ belongs to $Y$ independently with probability $p$, so $\abs{C\cap Y}\sim\operatorname{Bin}(\abs C,p)$, with expectation $p\abs C$. Since $0<p<1$ and $\abs C\ge R$, we have $p^3R/64\le p\abs C/2$. Therefore, Theorem \ref{thm:chernoff} implies
\[
\Prob\left(\abs{C\cap Y}<\frac{p^3R}{64}\right)
\le\Prob\left(\abs{C\cap Y}<\frac{p\abs C}{2}\right)
\le e^{-p\abs C/8}
\le e^{-pR/8}.
\]
Since there are at most $4^m$ such covers, the union bound shows that the probability that at least one of them satisfies $\abs{C\cap Y}<p^3R/64$ is at most
\[
4^m e^{-pR/8}
=\exp\left(m\log4-\frac{pR}{8}\right)
\le\exp\left(\frac{pR\log4}{32}-\frac{pR}{8}\right)
\le e^{-pR/16}
\le e^{-p^3R/256},
\]
where the inequalities are based on $m<pR/32$, $\log4<2$, and $p<1$.
This completes the proof.
\end{proof}

The proof that one middle layer works for all maximum antichains also requires a bound on binomial point probabilities. For this purpose, we recall the following theorem of Rosenthal~\cite{Rosenthal}.

\begin{theorem}[Rosenthal {\cite[Theorem 1]{Rosenthal}}]\label{thm:rosenthal}
For every fixed $\varepsilon\in(0,1/2]$, as $m\to\infty$,
\[
\sup_{\varepsilon\le p\le1-\varepsilon}\max_{j\in\{0,\ldots,m\}}\binom mj p^j(1-p)^{m-j}
=\frac{1+o(1)}{\sqrt{2\pi m\varepsilon(1-\varepsilon)}}.
\]
\end{theorem}

For fixed $p$, Theorem \ref{thm:rosenthal} has the following consequence.

\begin{lemma}\label{lem:binomial-atoms}
For each fixed $p\in(0,1)$ there is a constant $C_p>0$ such that, for every integer $m\ge1$ and $Z\sim\operatorname{Bin}(m,p)$, 
we have $\max_{j\in\mathbb Z}\Prob(Z=j)\le C_p/\sqrt m$.
\end{lemma}

\begin{proof}
Fix $p\in(0,1)$ and let $\varepsilon=\min\{p,1-p\}$. 
Then $\varepsilon\in(0,1/2]$, $p\in[\varepsilon,1-\varepsilon]$, and $\varepsilon(1-\varepsilon)=p(1-p)$. 
Since $Z$ takes values in $\{0,\ldots,m\}$, 
Theorem \ref{thm:rosenthal} implies that there is an integer $m_0=m_0(p)\ge2$ such that, for every $m\ge m_0$,
\[
\max_{j\in\mathbb Z}\Prob(Z=j)\le\frac{2}{\sqrt{2\pi mp(1-p)}}.
\]
For $1\le m<m_0$, the same maximum is at most $1\le\sqrt{m_0}/\sqrt m$. 
Thus the conclusion holds with $C_p=\max\{\sqrt{m_0},2/\sqrt{2\pi p(1-p)}\}$.
\end{proof}

We use the classical Hall's matching theorem \cite{Hall} in the following form.

\begin{theorem}[Hall \cite{Hall}]\label{thm:hall}
Let $H$ be a finite bipartite graph with parts $U,V$. There is a matching meeting every vertex of $U$ if and only if $\abs{N_H(A)}\ge\abs{A}$ for every $A\subseteq U$.
\end{theorem}

\section{Proof of Theorems \ref{thm:main} and \ref{thm:sharp}}\label{sec:proof}

We begin with a lemma relating closed families to minimal vertex covers. 
For disjoint vertex sets $U,V$ of a graph $H$, let $H[U,V]$ denote the bipartite graph with vertex set $U\cup V$ and all edges of $H$ between $U$ and $V$.
Recall that the middle inclusion graph $M$ is the bipartite graph with parts $L_k=\binom{[2k-1]}k$ and $L_{k-1}=\binom{[2k-1]}{k-1}$, as defined in the introduction.

\begin{lemma}\label{lem:auxiliary}
Suppose that $A\subseteq L_k$ is closed, $A\subseteq S\subseteq L_k$, and $F\subseteq N(A)$. 
Then $C=(S\setminus A)\cup(N(A)\setminus F)$ is a minimal vertex cover of $H=M[S,L_{k-1}\setminus F]$.
\end{lemma}

\begin{proof}
We first show that $C$ is a vertex cover of $H$. 
Let $uv\in E(H)$ with $u\in S$. If $u\in S\setminus A$, then $u\in C$. If $u\in A$, then $v\in N(A)\setminus F\subseteq C$. Since $S=(S\setminus A)\cup A$, these two cases show that $C$ covers every edge of $H$.

To prove minimality, it suffices to show that deleting any vertex from $C$ leaves an edge of $H$ uncovered. Let $x\in C$, and consider the two parts of $C$ separately.
Suppose first that $x\in S\setminus A$. Since $A$ is closed and $x\notin A$, there is a neighbor $y$ of $x$ in $M$ with $y\notin N(A)$. 
Because $F\subseteq N(A)$, we have $y\notin F$, so $xy$ is an edge of $H$. 
Since $y\in L_{k-1}\setminus N(A)$, we have $y\notin C$.
Thus $x$ is the only endpoint of $xy$ in $C$, and deleting $x$ leaves this edge uncovered.
Suppose next that $x\in N(A)\setminus F$. By the definition of $N(A)$, the vertex $x$ has a neighbor $y\in A$. Since $A\subseteq S$ and $x\notin F$, the edge $xy$ belongs to $H$. Also, $y\notin C$, because the vertices of $C$ in $S$ are precisely those in $S\setminus A$. Hence $x$ is again the only endpoint of $xy$ in $C$, and deleting $x$ leaves this edge uncovered.
In either case, deleting $x$ leaves an edge uncovered. Hence $C$ is minimal.
\end{proof}

\begin{proof}[\textbf{Proof of Theorem \ref{thm:main}}]
If $p=1$, then $X=V(M)$, so $\abs{N(A)\cap X}-\abs{A\cap X}=\abs{N(A)}-\abs A$. Thus the conclusion holds deterministically with $c=1$.

Assume henceforth that $0<p<1$ and consider families contained in $L_k$.
Theorem \ref{thm:small} already applies to families with $\ell\le\abs A\le(\log k)^8$.
It is enough to prove that, with probability $1-o(1/k)$, every closed, 2-linked family $A\subseteq L_k$ satisfying $\abs A>(\log k)^8$ and $\abs{N(A)}\ge(1+1/(2k))\abs A$ also satisfies
\[
\abs{N(A)\cap X}-\abs{A\cap X}\ge\frac{p^3}{256}\bigl(\abs{N(A)}-\abs A\bigr).
\]
For each such family, let $t=\abs{N(A)}-\abs A$. 
To apply Theorem \ref{thm:containers}, we establish the following lower bound on $t$.

\begin{claim}\label{clm:t}
For every family $A$ under consideration, $t\ge k(\log k)^7$ for all sufficiently large $k$.
\end{claim}

\begin{proof}
Let $a=\abs A$. 
If $a>k^3$, by $\abs{N(A)}\ge(1+1/(2k))\abs A$, then $t\ge a/(2k)>k^2/2\ge k(\log k)^7$ for sufficiently large $k$.
It remains to consider $a\le k^3$. 
Let $z\ge k$ be the unique real number such that $a=\binom{z}{k}$. 
Since $\binom{k+4}{k}\ge k^3\ge a$ for sufficiently large $k$, we have $z\le k+4$. 
It follows from Theorem \ref{thm:shadow} that
\[
\abs{N(A)}\ge\binom z{k-1}=\frac{k}{z-k+1}a\ge\frac{ka}{5}.
\]
Consequently, for sufficiently large $k$,
\[
t\ge\left(\frac{k}{5}-1\right)a\ge\frac{ka}{6}>\frac{k(\log k)^8}{6}\ge k(\log k)^7,
\]
as required.
\end{proof}

Let $\varepsilon=p^3/1024$ and fix an integer $t\ge k(\log k)^7$. 
By Theorem \ref{thm:containers}, there is a family $\W_t$ of pairs $(S,F)$ with $S\subseteq L_k$, $F\subseteq L_{k-1}$, and $\abs{\W_t}\le2^{\varepsilon t}$, 
such that the following event has probability at least $1-\exp(-k/\varepsilon)$: for every $A\in\A_t$, there exists $(S,F)\in\W_t$ satisfying
\begin{gather}
A\subseteq S,\quad F\subseteq N(A),\quad \abs S\le\abs F+\varepsilon t,\label{eq:container-inclusion}\\
\bigl|\abs{S\cap X}-p\abs S\bigr|\le\varepsilon t,
\quad \text{and} \quad
\bigl|\abs{F\cap X}-p\abs F\bigr|\le\varepsilon t.   \label{eq:container-concentration}
\end{gather}

The family $\W_t$ is fixed before $X$ is chosen, although the pair satisfying \eqref{eq:container-concentration} for a given $A$ may depend on $X$. We therefore bound the probability of failure over all pairs in $\W_t$. For each $(S,F)\in\W_t$, let $H_{S,F}=M[S,L_{k-1}\setminus F]$.
We also recall that 
\[
\mathcal{A}_t=\left\{A\subseteq L_k : A\text{ is $2$-linked},\ t=|N(A)|-|A|\ge\frac{|A|}{2k}\right\}.
\]

\begin{claim}\label{clm:simultaneous}
With probability at least $1-e^{-\varepsilon t}$, for every $(S,F)\in\W_t$, every minimal vertex cover $C$ of $H_{S,F}$ with $\abs C\ge t/2$ satisfies
\begin{equation}\label{eq:sampled-cover}
\abs{C\cap X}\ge\frac{p^3t}{128}=8\varepsilon t.
\end{equation}
\end{claim}

\begin{proof}
Fix $(S,F)\in\W_t$. The graph $H_{S,F}$ is independent of the choice of $X$, since the pair $(S,F)$ was fixed before $X$ was chosen. Each of its vertices belongs to $X\cap V(H_{S,F})$ independently with probability $p$. Moreover, every vertex cover $C$ of $H_{S,F}$ is contained in $V(H_{S,F})$, so $C\cap(X\cap V(H_{S,F}))=C\cap X$.
Lemma \ref{lem:cover}, applied to $H_{S,F}$ with $R=t/2$, therefore shows that, with probability at least $1-\exp(-p^3(t/2)/256)=1-e^{-2\varepsilon t}$, every minimal vertex cover $C$ of this graph with $\abs C\ge t/2$ satisfies \eqref{eq:sampled-cover}, since $p^3(t/2)/64=p^3t/128=8\varepsilon t$. 

Summing these failure probabilities over all pairs in $\W_t$, we find that the probability that some graph $H_{S,F}$ has a minimal vertex cover $C$ with $\abs C\ge t/2$ violating \eqref{eq:sampled-cover} is at most
\[
\abs{\W_t}e^{-2\varepsilon t}
\le2^{\varepsilon t}e^{-2\varepsilon t}
=e^{-(2-\log2)\varepsilon t}
\le e^{-\varepsilon t}.
\]
It follows that, with probability at least $1-e^{-\varepsilon t}$, \eqref{eq:sampled-cover} holds for all pairs in $\W_t$ and all minimal vertex covers of the corresponding graphs with size at least $t/2$. This proves the claim.
\end{proof}

We can now combine the container properties with Claim \ref{clm:simultaneous} to obtain the expansion bound for each fixed $t$.

\begin{claim}\label{clm:fixed-t-expansion}
For every integer $t\ge k(\log k)^7$, with probability at least $1-e^{-k/\varepsilon}-e^{-\varepsilon t}$, every closed $A\in\A_t$ satisfies
\[
\abs{N(A)\cap X}-\abs{A\cap X}\ge\frac{p^3t}{256}.
\]
\end{claim}

\begin{proof}
Both the container event and the event in Claim \ref{clm:simultaneous} hold with probability at least $1-e^{-k/\varepsilon}-e^{-\varepsilon t}$.
Suppose that both events hold, and fix such a realization of $X$. Let $A\in\A_t$ be closed, and choose $(S,F)\in\W_t$ satisfying \eqref{eq:container-inclusion} and \eqref{eq:container-concentration}.

Let $G=N(A)$, $d=\abs S-\abs F$, and $C=(S\setminus A)\cup(G\setminus F)$. Since $A$ is closed, $A\subseteq S$, and $F\subseteq G$, Lemma \ref{lem:auxiliary} implies that $C$ is a minimal vertex cover of $H_{S,F}$. The sets $S\setminus A$ and $G\setminus F$ lie in different parts of $M$ and are therefore disjoint. Hence
\begin{equation}\label{eq:size-cover}
\abs C=(\abs S-\abs A)+(\abs G-\abs F)
=(\abs G-\abs A)+(\abs S-\abs F)=t+d.
\end{equation}

To use the bound on $\abs{C\cap X}$, we express the desired difference in terms of $C$. Since $A\subseteq S$ and $F\subseteq G$, we have $\abs{(S\setminus A)\cap X}=\abs{S\cap X}-\abs{A\cap X}$ and $\abs{(G\setminus F)\cap X}=\abs{G\cap X}-\abs{F\cap X}$. The two parts of $C$ are disjoint, so
\[
\abs{C\cap X}
=\bigl(\abs{S\cap X}-\abs{A\cap X}\bigr)
+\bigl(\abs{G\cap X}-\abs{F\cap X}\bigr).
\]
Rearranging, we obtain
\begin{equation}\label{eq:surplus-identity}
\abs{G\cap X}-\abs{A\cap X}
=\abs{F\cap X}-\abs{S\cap X}+\abs{C\cap X}.
\end{equation}
By \eqref{eq:container-concentration}, $\abs{F\cap X}\ge p\abs F-\varepsilon t$ and $\abs{S\cap X}\le p\abs S+\varepsilon t$. 
Thus
\[
\abs{F\cap X}-\abs{S\cap X}
\ge p(\abs F-\abs S)-2\varepsilon t
=-pd-2\varepsilon t.
\]
Together with \eqref{eq:surplus-identity}, this yields
\[
\abs{G\cap X}-\abs{A\cap X}
\ge-pd-2\varepsilon t+\abs{C\cap X}.
\]
We distinguish two cases according to whether $d\le-t/2$ or $d>-t/2$.

If $d\le-t/2$, then $-pd\ge pt/2$, and $\abs{C\cap X}\ge0$ implies
\[
\abs{G\cap X}-\abs{A\cap X}
\ge\frac{pt}{2}-2\varepsilon t
\ge\frac{pt}{4}
\ge\frac{p^3t}{256}.
\]
Here $2\varepsilon=p^3/512\le p/4$ and $p^3/256\le p/4$, since $0<p<1$.

If $d>-t/2$, by \eqref{eq:size-cover}, we have $\abs C>t/2$. Since $C$ is a minimal vertex cover of $H_{S,F}$, Claim \ref{clm:simultaneous} yields $\abs{C\cap X}\ge p^3t/128=8\varepsilon t$. Also, \eqref{eq:container-inclusion} implies $d\le\varepsilon t$. Consequently,
\[
\abs{G\cap X}-\abs{A\cap X}
\ge-pd-2\varepsilon t+8\varepsilon t
\ge(6-p)\varepsilon t
\ge4\varepsilon t
=\frac{p^3t}{256}.
\]

The desired inequality therefore holds for every closed $A\in\mathcal A_t$ on the same event. This proves the claim.
\end{proof}

We now sum the failure probabilities in Claim \ref{clm:fixed-t-expansion} over the possible values of $t$.

Let $T=\lceil k(\log k)^7\rceil$. By Claim \ref{clm:t}, every family $A\subseteq L_k$ satisfying the hypotheses of the theorem and $\abs A>(\log k)^8$ has $t=\abs{N(A)}-\abs A\ge T$. 
Since $N(A)\subseteq L_{k-1}$, we also have $t\le\abs{L_{k-1}}=\binom{2k-1}{k-1}<4^k$. 
Thus there are fewer than $4^k$ possible values of $t$. For each such value, Claim \ref{clm:fixed-t-expansion} gives one event on which the estimate holds for all closed $A\in\A_t$. 
The probability that any of these large families violates the desired estimate is therefore at most
\begin{equation}\label{eq:large-failure}
\begin{aligned}
\sum_{t=T}^{\abs{L_{k-1}}}\left(e^{-k/\varepsilon}+e^{-\varepsilon t}\right)
\le 4^k e^{-k/\varepsilon}+\sum_{t=T}^{\infty}e^{-\varepsilon t}
=e^{-(1/\varepsilon-\log4)k}+\frac{e^{-\varepsilon T}}{1-e^{-\varepsilon}}=o(1/k).
\end{aligned}
\end{equation}
Indeed, $1/\varepsilon=1024/p^3\ge1024>\log4$, so the first term decreases exponentially in $k$. 
For the second term, $\varepsilon>0$ is fixed and $T\ge k(\log k)^7$, so $k e^{-\varepsilon T}\le\exp(\log k-\varepsilon k(\log k)^7)\to0$, 
while $1-e^{-\varepsilon}$ is a fixed positive constant. 
Hence, with probability $1-o(1/k)$, every such large family satisfies the required inequality with constant $p^3/256$.

Combining this estimate with Theorem \ref{thm:small} proves the assertion for $A\subseteq L_k$ with $c=\min\{c_0,p^3/256\}$.

\medskip
To extend the assertion to families contained in $L_{k-1}$, we use complementation. For $v\in V(M)$, let $\phi(v)=[2k-1]\setminus v$, and for $B\subseteq V(M)$, let $\phi(B)=\{\phi(v):v\in B\}$. The map $\phi$ interchanges $L_k$ and $L_{k-1}$. Moreover, $u\subseteq v$ if and only if $\phi(v)\subseteq\phi(u)$, so $\phi$ is an automorphism of $M$ and $N(\phi(A))=\phi(N(A))$. It preserves connectedness and neighborhood containment, and hence preserves the 2-linked property and closedness. It also preserves $\abs A$ and $\abs{N(A)}$, so every family satisfying the hypotheses in one part is mapped to a family satisfying them in the other part.

Since $\phi$ permutes the vertices of $M$, the random set $\phi(X)$ has the same distribution as $X$. Also,
\[
\abs{N(\phi(A))\cap\phi(X)}-\abs{\phi(A)\cap\phi(X)}
=\abs{N(A)\cap X}-\abs{A\cap X}.
\]
Applying the bound for $L_k$ to $\phi(X)$ proves the same bound for $L_{k-1}$ with failure probability $o(1/k)$. The total failure probability for the two parts is still $o(1/k)$, completing the proof.
\end{proof}

\begin{proof}[\textbf{Proof of Theorem \ref{thm:sharp}}]
Fix $c>0$ and let $q=1-p$. Since $k \to \infty$ and $\ell$ is fixed, we may assume $k>\ell$ and $k\ge3$. 

\begin{claim}\label{clm:sharp-packing}
There exists a collection $\mathcal D\subseteq L_{k-1}$ with $\abs{\mathcal D}\ge4^k/(6k^5)$ such that $\abs{B\setminus B'}\ge3$ for distinct $B,B'\in\mathcal D$.
\end{claim}

\begin{proof}
Starting with all members of $L_{k-1}$ as candidates, repeatedly choose a remaining candidate $B$, add it to $\mathcal D$, and delete all remaining candidates $B'$ with $\abs{B\setminus B'}\le2$, including $B$ itself. 
Continue until no candidates remain. 
By construction, any two selected sets have the required separation: the later one was not deleted when the earlier one was selected.

For a fixed $B\in L_{k-1}$, a set $B'$ with $\abs{B\setminus B'}=j$ is obtained uniquely by deleting $j$ elements of $B$ and adding $j$ elements of $[2k-1]\setminus B$.
Since $\abs B=k-1$ and $\abs{[2k-1]\setminus B}=k$, each step deletes at most
\[
\sum_{j=0}^{2}\binom{k-1}{j}\binom{k}{j}
=1+k(k-1)+\frac{k(k-1)^2(k-2)}4
\le k^2+\frac{k^4}{4}
\le k^4
\]
candidates. 
Since the procedure ends only when all candidates have been deleted, it follows that $\binom{2k-1}{k-1}\le k^4\abs{\mathcal D}$.
Moreover, $\binom{2k-1}{k-1}=\frac12\binom{2k}{k}$ and $4^k=(1+1)^{2k}=\sum_{j=0}^{2k}\binom{2k}{j}\le(2k+1)\binom{2k}{k}$.
Hence
\begin{equation}\label{eq:packing}
\abs{\mathcal D}\ge\frac{1}{2k^4}\binom{2k}{k}
\ge\frac{4^k}{(4k+2)k^4}
\ge\frac{4^k}{6k^5},
\end{equation}
as required.
\end{proof}

Fix a collection $\mathcal D$ as in Claim \ref{clm:sharp-packing}. 
For each $B\in\mathcal D$, we have $\abs{[2k-1]\setminus B}=k>\ell$, so we can choose distinct elements $x_1,\ldots,x_\ell\in[2k-1]\setminus B$ and define $A_B=\{B\cup\{x_i\}:1\le i\le\ell\}$. 
The distinctness of the $x_i$ implies $\abs{A_B}=\ell$. 
For each $B$, choose these elements before choosing $X$.
The following claim establishes the required properties of these families and the disjointness needed for the probability estimates.

\begin{claim}\label{clm:sharp-families}
For every $B\in\mathcal D$, the family $A_B$ is closed and 2-linked, has size $\ell$, and satisfies
\begin{equation}\label{eq:sharp-size}
g:=\abs{N(A_B)}=1+\ell(k-1)\quad \text{and} \quad t:=g-\ell=\ell k-2\ell+1.
\end{equation}
In particular, $g\ge(1+1/(2k))\ell$. Moreover, the vertex sets $A_B\cup N(A_B)$, $B\in\mathcal D$, are pairwise disjoint.
\end{claim}

\begin{proof}
All members of $A_B$ have the common neighbor $B$, and every vertex of $N(A_B)$ is adjacent to a member of $A_B$. Hence the subgraph induced by $A_B\cup N(A_B)$ is connected, so $A_B$ is 2-linked.

The neighbors of $B\cup\{x_i\}$ are precisely its $(k-1)$-subsets. Deleting $x_i$ yields $B$, whereas deleting an element $b\in B$ yields $(B\setminus\{b\})\cup\{x_i\}$. Considering all $1\le i\le\ell$, we obtain
\[
N(A_B)=\{B\}\cup\bigl\{(B\setminus\{b\})\cup\{x_i\}:b\in B,\ 1\le i\le\ell\bigr\}.
\]
Each set in the second family contains exactly one element outside $B$, namely $x_i$, and omits exactly one element of $B$, namely $b$. Since the $x_i$ are distinct, the set uniquely determines the pair $(b,i)$. Thus the second family consists of exactly $\ell(k-1)$ distinct sets, none of which equals $B$. Consequently, $g=\abs{N(A_B)}=1+\ell(k-1)$ and $t=g-\ell=\ell k-2\ell+1$, proving \eqref{eq:sharp-size}.
Since $k\ge3$, we have $t=\ell(k-2)+1\ge\ell\ge\ell/(2k)$, and therefore $g=\ell+t\ge(1+1/(2k))\ell$.

To prove closedness, observe that two distinct members of $L_k$ have at most one common neighbor in $L_{k-1}$. 
Indeed, any such neighbor is a $(k-1)$-subset of their intersection, whose size is at most $k-1$. 
Thus, for any $u\in L_k\setminus A_B$,
\[
\abs{N(u)\cap N(A_B)}
\le\sum_{v\in A_B}\abs{N(u)\cap N(v)}
\le\abs A_B =\ell<k=\abs{N(u)}.
\]
It follows that $N(u)\nsubseteq N(A_B)$ for every such $u$, and therefore $A_B$ is closed.

Finally, let $B,B'\in\mathcal D$ be distinct. If $A_B$ and $A_{B'}$ had a common member, that $k$-set would contain $B\cup B'$. 
Since $|B\cup B'|=|B'|+|B\setminus B'|=(k-1)+|B\setminus B'|$, this would imply $(k-1)+\abs{B\setminus B'}\le k$, contrary to $\abs{B\setminus B'}\ge3$. If $U\in N(A_B)\cap N(A_{B'})$, the description of the neighborhoods above would imply $\abs{B\setminus U}\le1$ and $\abs{U\setminus B'}\le1$. Hence
$\abs{B\setminus B'}\le\abs{B\setminus U}+\abs{U\setminus B'}\le2$, again a contradiction. 
Since $L_k$ and $L_{k-1}$ are disjoint, there are no other possible intersections between $A_B\cup N(A_B)$ and $A_{B'}\cup N(A_{B'})$.
Therefore, the vertex sets $A_B\cup N(A_B)$, $B\in\mathcal D$, are pairwise disjoint.
\end{proof}

By Claim \ref{clm:sharp-families}, the theorem follows if, with probability tending to $1$, there exists $B\in\mathcal D$ such that
\[
\abs{N(A_B)\cap X}-\abs{A_B\cap X}<c\bigl(\abs{N(A_B)}-\abs{A_B}\bigr)=ct.
\]
Since the sets $A_B\cup N(A_B)$ are pairwise disjoint, the choices made by $X$ on these sets are independent. We now consider two cases according to the value of $p$.

\medskip
\noindent\textit{Case 1.} $p<1-2^{-2/\ell}$.
\medskip

Since $q=1-p$, we have $q>2^{-2/\ell}$ and hence $4q^\ell>1$. For each $B\in\mathcal D$, let $E_B$ be the event that $A_B\subseteq X$ and $N(A_B)\cap X=\varnothing$. We will show that at least one $E_B$ occurs with probability tending to $1$.
The $\ell$ members of $A_B$ and the $g$ members of $N(A_B)$ lie in disjoint layers. Hence $\Prob(E_B)=p^\ell q^g$ by independence. Combining \eqref{eq:packing} and \eqref{eq:sharp-size}, we obtain
\[
\abs{\mathcal D}p^\ell q^g
\ge\frac{4^k}{6k^5}p^\ell q^{\ell k-\ell+1}
=\frac{p^\ell q^{1-\ell}}{6k^5}(4q^\ell)^k
\longrightarrow\infty.
\]
Indeed, $p^\ell q^{1-\ell}/6$ is a fixed positive constant, and $4q^\ell>1$, so the exponential factor $(4q^\ell)^k$ grows faster than $k^5$.

Since the events are mutually independent, we deduce that 
\[
\Prob\left(\bigcap_{B\in\mathcal D}E_B^{\mathrm c}\right)
=\prod_{B\in\mathcal D}\bigl(1-\Prob(E_B)\bigr)
=(1-p^\ell q^g)^{\abs{\mathcal D}}
\le\exp\bigl(-\abs{\mathcal D}p^\ell q^g\bigr)
=o(1),
\]
where the inequality uses $1-u\le e^{-u}$. Therefore, with probability tending to $1$, there exists $B\in\mathcal D$ for which $E_B$ occurs.
For this $B$, we have $\abs{A_B\cap X}=\ell$ and $\abs{N(A_B)\cap X}=0$. Since $c>0$ and $t>0$,
\[
\abs{N(A_B)\cap X}-\abs{A_B\cap X}
=-\ell<ct
=c\bigl(\abs{N(A_B)}-\abs{A_B}\bigr).
\]
Thus $A_B$ violates \eqref{eq:expansion}. 
Moreover, $E_B$ ensures $A_B\subseteq X$ and $N(A_B)\cap X=\varnothing$, 
which proves the additional conclusion for $p<1-2^{-2/\ell}$.

\medskip
\noindent\textit{Case 2.} $p=1-2^{-2/\ell}$.
\medskip

In this case, $4q^\ell=1$. 
For each $B\in\mathcal D$, let $F_B$ be the event that $A_B\subseteq X$ and $\abs{N(A_B)\cap X}=6$. 
Since $g=\ell k-\ell+1\to\infty$, we have $g\ge6$ for all sufficiently large $k$, and independence yields $\Prob(F_B)=p^{\ell+6}q^{g-6}\binom{g}{6}$. By \eqref{eq:packing} and \eqref{eq:sharp-size},
\[
\sum_{B\in\mathcal D}\Prob(F_B)\ge\frac{4^k}{6k^5}p^{\ell+6}q^{\ell k-\ell-5}\binom g6=\frac{p^{\ell+6}q^{-\ell-5}}{6k^5}\binom g6\longrightarrow\infty,
\]
because $\binom g6/k^5\sim\ell^6k/720$. The events $F_B$ are mutually independent by Claim \ref{clm:sharp-families}. Therefore,
\[
\Prob\left(\bigcap_{B\in\mathcal D}F_B^{\mathrm c}\right)\le\exp\left(-\sum_{B\in\mathcal D}\Prob(F_B)\right)=o(1).
\]
On $F_B$, we have $\abs{N(A_B)\cap X}-\abs{A_B\cap X}=6-\ell<ct$ for all sufficiently large $k$, since $c>0$ is fixed and $t=\ell k-2\ell+1\to\infty$. It follows that, with high probability, some $A_B$ violates \eqref{eq:expansion}. By Claim \ref{clm:sharp-families}, this family also satisfies all the required structural conditions.

The two cases complete the proof.
\end{proof}

\section{Maximum antichains}\label{sec:structure}

We prove Theorem \ref{thm:structure} by extending the proof of \cite[Theorem 2]{BK}. 
For this purpose, we first extend the expansion bound to the other layers and then bound the total size of defects of size less than the fixed integer $\ell$. 

\begin{lemma}\label{lem:all-layers}
Fix an integer $\ell\ge1$ and $p\in(1-2^{-2/\ell},1)$. There is a constant $c>0$ such that the following holds with high probability for $X=(\B_n)_p$. Every closed, 2-linked $A\subseteq\mathcal L_r$ with $\abs A\ge\ell$ and $r\notin\{\lfloor n/2\rfloor,\lceil n/2\rceil\}$ satisfies
\begin{equation}\label{eq:all-layers}
\abs{\partial A\cap X}-\abs{A\cap X}\ge c\bigl(\abs{\partial A}-\abs A\bigr)>0.
\end{equation}
If $n=2k-1$, the same conclusion holds in either middle layer whenever $\ell\le\abs A\le\frac35\binom nk$.
\end{lemma}

\begin{proof}
Let $c=c(p,\ell)>0$ be the constant in Theorem \ref{thm:main}. 
We consider the layers above the middle layers. 
Fix $r>\lceil n/2\rceil$, and let $A\subseteq\mathcal L_r$ be closed and 2-linked with $\abs A\ge\ell$. 
Then $\partial A=\partial_*A$. 
Each member of $A$ contains exactly $r$ subsets of size $r-1$, while each member of $\partial_*A$ is contained in at most $n-r+1$ members of $A$. 
Counting these containment relations in two ways yields $r\abs{A}\le(n-r+1)\abs{\partial_*A}$.
Since $2r-n-1\ge1$ and $2r\ge n$, we conclude that
\[
\abs{\partial_*A}
\ge\frac{r}{n-r+1}\abs A
=\left(1+\frac{2r-n-1}{n-r+1}\right)\abs A
\ge\left(1+\frac1n\right)\abs A
\ge\left(1+\frac1{2r}\right)\abs A.
\]
We obtain that $\abs{N(A)}=\abs{\partial_*A}\ge(1+1/(2r))\abs A$, as required by the neighborhood size condition in Theorem \ref{thm:main} with $k=r$.

The assumption $r>\lceil n/2\rceil$ also implies $[n]\subseteq[2r-1]$, so we may regard $A$ as a family in $\binom{[2r-1]}r$. 
Its lower shadow is unchanged, because every subset of a member of $A$ is still contained in $[n]$. Consequently, the graph induced by $A\cup\partial_*A$ is unchanged, so $A$ remains 2-linked.

To apply Theorem \ref{thm:main}, we must also check that $A$ remains closed in the enlarged layer. 
Suppose that $u\in\binom{[2r-1]}r\setminus A$. 
If $u\subseteq[n]$, the original closedness of $A$ implies that some $(r-1)$-subset of $u$ lies outside $\partial_*A$. 
Otherwise, choose $z\in u\setminus[n]$. 
Since $r\ge2$, there is an element $w\in u\setminus\{z\}$. 
The set $u\setminus\{w\}$ still contains $z$, and therefore does not belong to $\partial_*A$. 
In either case, adding $u$ to $A$ enlarges its lower shadow. Thus $A$ remains closed.

Since $n\le2r-2$, extend the original sample to $\binom{[2r-1]}r\cup\binom{[2r-1]}{r-1}$ by retaining each additional vertex independently with probability $p$, independently of the original sample. 
The resulting sample has the distribution required by Theorem \ref{thm:main} with $k=r$. 
For every $A\subseteq\mathcal L_r$, its neighborhood remains $\partial_*A$, 
and the extension changes neither $A\cap X$ nor $\partial_*A\cap X$. 
We can therefore apply Theorem \ref{thm:main} to obtain \eqref{eq:all-layers} for all families under consideration in $\mathcal L_r$, with failure probability at most $q(r)=o(1/r)$.

For fixed $p$ and $\ell$, the bound $q(r)$ does not depend on $n$. 
Given $\eta>0$, for all sufficiently large $n$ and every relevant $r\ge n/2$, we have $q(r)\le\eta/r\le2\eta/n$. 
Hence the total failure probability over these layers is at most
\[
\sum_{r=\lceil n/2\rceil+1}^{n}q(r)\le n\cdot\frac{2\eta}{n}=2\eta.
\]
Since $\eta>0$ is arbitrary, the total failure probability is $o(1)$. Thus \eqref{eq:all-layers} holds for all families under consideration above the middle layers with probability $1-o(1)$.

\medskip
The assertion for layers below the middle layers, where $r<\lfloor n/2\rfloor$, follows by applying the complement map $v\mapsto[n]\setminus v$. 
This map sends $\mathcal L_r$ to $\mathcal L_{n-r}$ and upper shadows to lower shadows. 
It preserves closedness, the 2-linked property, and all relevant cardinalities. 
Moreover, the image of $X$ has the same distribution as $X$. 
The preceding argument therefore proves \eqref{eq:all-layers} in all layers below the middle layers, with the same constant $c$ and failure probability $o(1)$.

\medskip
For the two middle layers when $n=2k-1$, we use the logarithmic expansion bound. 
By Theorem \ref{thm:log-expansion}, and by complementation for the lower middle layer, every family $A$ in either middle layer with $\ell\le\abs A\le\frac35\binom nk$ satisfies
\[
\abs{\partial A}-\abs A
\ge\frac{\abs A}{k}\log\frac{\binom nk}{\abs A}
\ge\frac{\log(5/3)}{k}\abs A
>\frac{\abs A}{2k}.
\]
The last inequality uses $\log(5/3)>1/2$. 
Hence Theorem \ref{thm:main} gives \eqref{eq:all-layers} for all such closed, 2-linked families in both middle layers, with failure probability $o(1/k)=o(1)$.

\medskip
Combining the estimates for the upper layers, the lower layers, and, when $n$ is odd, the two middle layers, we obtain a total failure probability of $o(1)$. The deterministic estimates above also ensure that $\abs{\partial A}-\abs A>0$ in every case, completing the proof.
\end{proof}

\begin{lemma}\label{lem:few-defects}
Fix an integer $\ell\ge1$ and $p\in(0,1)$. There is a constant $\eta>0$ such that, with high probability, the sum of the sizes of all distinct defects of size less than $\ell$ in $X=(\B_n)_p$ is at most $2^{(1-\eta)n}$. Each defect is counted once, so a vertex lying in several defects contributes once for each defect containing it.
\end{lemma}

\begin{proof}
If $\ell=1$, the argument is immediate, since there are no nonempty defects of size less than $\ell$.
We may therefore assume that $\ell\ge2$ and let $q=1-p$. 

To count the possible families of each size, we do not impose closedness.
In each layer $\mathcal L_r$ with $r\ne n/2$, join two distinct members $u,v$ when $\partial\{u\}$ and $\partial\{v\}$ have a common member. A common lower neighbor must equal $u\cap v$, and a common upper neighbor must equal $u\cup v$. In either case, adjacent members have exactly $r-1$ elements in common. Thus every neighbor of $u$ can be obtained by deleting one of its $r$ elements and adding one of the $n-r$ elements outside $u$. 
The maximum degree of this graph is therefore at most $r(n-r)\le n^2$.
Every 2-linked family is connected in this graph and admits an ordering in which each member after the first is adjacent to an earlier member. 
Indeed, starting from any member, connectivity ensures that whenever some members remain unchosen, one of them is adjacent to a chosen member and can be chosen next. 
Across all layers, the first member has at most $2^n$ choices, and its size determines the layer. 
At step $j$, there are at most $j-1$ choices for an earlier neighbor and at most $n^2$ choices for the next member. 
Since every 2-linked family has at least one such ordering and each ordering determines only one family, 
the number of distinct 2-linked families of size $a$ is at most
\[
2^n\prod_{j=2}^{a}\left((j-1)n^2\right)
=2^n(a-1)!n^{2(a-1)}.
\]

Now fix such a family $A$ with $1\le a=\abs A<\ell$. 
To estimate the probability that $A\subseteq X$ and $\abs{\partial A\cap X}\le a$, 
we need a lower bound on $g=\abs{\partial A}$. 
Since each member of $A$ has $r$ shadow neighbors when $r>n/2$, and $n-r$ shadow neighbors when $r<n/2$, 
each has at least $n/2$ and at most $n$ shadow neighbors. 
As observed above, two distinct members have at most one common shadow neighbor.
Since $\partial A=\bigcup_{v\in A}\partial\{v\}$, we obtain the following lower bound by subtracting all pairwise intersections from the sum of the individual sizes:
\[
\begin{aligned}
g
\ge\sum_{v\in A}\abs{\partial\{v\}}
-\sum_{\{u,v\}\subseteq A}\abs{\partial\{u\}\cap\partial\{v\}}
\ge\frac{an}{2}-\binom a2.
\end{aligned}
\]
Here the second sum runs over the $\binom a2$ unordered pairs of distinct members of $A$, and each intersection has size at most one. Also, $g\le\sum_{v\in A}\abs{\partial\{v\}}\le an$.

Since $A$ and $\partial A$ lie in different layers, their sampling events are independent. Consequently,
\[
\Prob\bigl(A\subseteq X,\ \abs{\partial A\cap X}\le a\bigr)
=p^a\sum_{i=0}^{a}\binom gi p^i q^{g-i}
\le(a+1)(an)^a q^{an/2-\binom a2-a},
\]
where we used $p^a,p^i\le1$, $\binom gi\le g^i\le(an)^a$, and
$q^{g-i}\le q^{g-a}\le q^{an/2-\binom a2-a}$, because $0<q<1$ and $i\le a$.

Let
\[
Z=\sum_{\substack{A\text{ is a defect in }X\\1\le\abs A<\ell}}\abs A,
\]
where the sum runs over all distinct defects of size less than $\ell$ in $X$.
Every defect in this sum is among the families counted above. 
Combining the counting and probability estimates, the linearity of expectation gives
\[
\begin{aligned}
\mathbb E Z
\le 2^n\sum_{a=1}^{\ell-1}
a!(a+1)a^a n^{3a-2}q^{an/2-\binom a2-a}
\le Cn^{3\ell}2^nq^{n/2},
\end{aligned}
\]
where $C=C(p,\ell)$.
The last inequality uses $1\le a<\ell$ and $q^{an/2}\le q^{n/2}$. 

Choose $\eta=\min\{1/4,-\log q/(4\log2)\}>0$.
Then $q^{n/2}\le2^{-2\eta n}$, so Markov's inequality implies
\[
\Prob\bigl(Z>2^{(1-\eta)n}\bigr)
\le\frac{\mathbb E Z}{2^{(1-\eta)n}}
\le Cn^{3\ell}2^{-\eta n}
=o(1).
\]
This proves the lemma.
\end{proof}

\begin{proof}[\textbf{Proof of Theorem \ref{thm:structure}}]
The proof has two parts. 
We first establish the required form for each maximum antichain with respect to some middle layer. When $n$ is odd, this layer may depend on the antichain, so a further argument is needed to show that one middle layer works for all maximum antichains.

Let $q=1-p$, let $c>0$ be the constant in Lemma \ref{lem:all-layers}, and let $\eta=\min\{1/4,-\log q/(4\log2)\}$. Let $\mathcal E$ be the intersection of the events in Lemmas \ref{lem:all-layers} and \ref{lem:few-defects}, so $\Prob(\mathcal E)=1-o(1)$. The stated choice of $\eta$ is also valid when $\ell=1$. For the first part of the proof, fix $X$ in $\mathcal E$ and an arbitrary maximum antichain $\mathcal F\subseteq X$. Let $\mathcal F_r=\mathcal F\cap\mathcal L_r$. All estimates below hold for sufficiently large $n$, depending only on $p$ and $\ell$.

For $A\subseteq\mathcal L_r$ with $r\ne n/2$, the closure $[A]$ has the same shadow as $A$. If $A$ is 2-linked, then so is $[A]$, since each added vertex shares a shadow neighbor with a member of $A$. Distinct 2-linked components have disjoint shadows. Each component $C$ of a closed family is itself closed, since every vertex $u\in\mathcal L_r$ with $\partial\{u\}\subseteq\partial C$ belongs to the family and is joined to $C$ through a common shadow neighbor.

These observations lead to the following description of the components in an extreme occupied layer.

\begin{claim}\label{clm:extreme-defects}
If $\mathcal L_r$ is the highest occupied layer of $\mathcal F$ and $r>\lceil n/2\rceil$, then every 2-linked component of $\mathcal F_r$ is a defect of size less than $\ell$.
The same conclusion holds for $r=k$ when $n=2k-1$, $\mathcal L_k$ is the highest occupied layer of $\mathcal F$, and $\abs{[\mathcal F_k]}\le\frac35\binom nk$.
In either case, $\abs{\mathcal F_r}\le2^{(1-\eta)n}$. The corresponding assertions hold for the lowest occupied layer by complementation.
\end{claim}

\begin{proof}
Let $C$ be a 2-linked component of $\mathcal F_r$. Replacing $C$ by $\partial_*C\cap X$ preserves the antichain property. A new member cannot be contained in another member of $\mathcal F_r$, since distinct components have disjoint lower shadows. If it contained a remaining member of a lower layer, that member would also be contained in a member of $C$, contradicting the antichain property of $\mathcal F$. This also excludes overlap with the remaining family. The resulting antichain cannot be larger than $\mathcal F$, so $\abs{\partial_*C\cap X}\le\abs C$.

If $\abs{[C]}\ge\ell$, the closed, 2-linked family $[C]$ satisfies the hypotheses of Lemma \ref{lem:all-layers}.
In the middle layer case, its size condition follows from $[C]\subseteq[\mathcal F_k]$. Since $\partial_*[C]=\partial_*C$, the lemma implies
$\abs{\partial_*C\cap X}>\abs{[C]\cap X}\ge\abs C$, a contradiction.
Thus $\abs C<\ell$. To see that $C$ is closed, recall that two distinct members of a layer have at most one common shadow neighbor. Hence any vertex of the same layer outside $C$ has at most $\abs C<\ell$ shadow neighbors in $\partial_*C$, but at least $n/2>\ell$ shadow neighbors in total for sufficiently large $n$. Its shadow is therefore not contained in $\partial_*C$, which proves that $C$ is closed.
Together with the inequality above, this shows that $C$ is a defect. Summing over the components and applying Lemma \ref{lem:few-defects} proves the size bound. Complementation proves the assertions for the lowest layer.
\end{proof}

For a defect $C\subseteq\mathcal F$, we have $\abs{\partial C\cap X}\le\abs C$. Thus replacing $C$ by $\partial C\cap X$ cannot increase the size of $\mathcal F$. To obtain a larger antichain, we instead remove members from two consecutive layers and add sets from the next lower layer.

Suppose that $r>\lceil n/2\rceil$ is the highest occupied layer. Let $b=\abs{\mathcal F_r}$, $D=\partial_*\mathcal F_r$, and $d=\abs D$.
By Claim \ref{clm:extreme-defects}, the components of $\mathcal F_r$ are defects of size less than $\ell$. 
By $r>n/2$ and $\abs{C}<\ell$, for sufficiently large $n$, each component $C$ has at least $r\abs{C}-\binom{\abs C}{2}\ge n\abs{C}/3$ lower neighbors. 
Since distinct components have disjoint shadows, we deduce that
\begin{equation}\label{eq:top-shadow}
\frac n3 b\le d\le nb\quad  \text{and} \quad b\le2^{(1-\eta)n}.
\end{equation}

We describe this replacement under the assumption $2r-3\ge n$, which implies $r-1>n/2$. 
Let $U$ be the union of the 2-linked components of $D\cup\mathcal F_{r-1}$ that meet $D$, with 2-linkedness taken with respect to lower shadows. 
Let $V=U\cap\mathcal F_{r-1}$, so $U=D\cup V$. 
Here $D\cap V=\varnothing$ because each member of $D$ is contained in a member of $\mathcal F_r$ and $\mathcal F$ is an antichain. Finally, let $a=\abs{[U]}$ and $t=\abs{\partial_*U}-a$, where the closure is taken with respect to the lower shadow in layer $r-1$.

We next show that every 2-linked component of $[U]$ meets $U$ and hence meets $D$. Indeed, each vertex added by closure shares a lower neighbor with a member of $U$, and each component of $U$ meets $D$ by construction. If $v\in D$ lies in such a component, choose $w\in\mathcal F_r$ with $v\subset w$. The $r$ members of $\partial_*\{w\}$ lie in $D$ and have pairwise common lower neighbors, so they belong to this component. Thus every component of $[U]$ has at least $r$ members.

\begin{claim}\label{clm:two-layer-replacement}
Suppose that every 2-linked component of $[U]$ satisfies the hypotheses of Lemma \ref{lem:all-layers}, and that $t\ge a/(2n)$. Then
\begin{equation}\label{eq:two-layer-replacement}
(\mathcal F\setminus(\mathcal F_r\cup V))\cup(\partial_*U\cap X)
\end{equation}
is an antichain with more members than $\mathcal F$.
\end{claim}

\begin{proof}
To check the antichain property, observe that the remaining members in layer $r-1$ have lower shadows disjoint from $\partial_*U$, by the choice of $U$. If a remaining member in a lower layer were contained in a new member, it would be contained in a member of $U$. Since $U=D\cup V$, it would then be contained in a member of either $V$ or $\mathcal F_r$, contradicting the original antichain property. These observations also show that the new members are disjoint from the remaining family.

To compare the sizes of the two antichains, apply Lemma \ref{lem:all-layers} to the closed components of $[U]$. Since their shadows are disjoint, summing the resulting inequalities yields
\begin{equation}\label{eq:two-layer-gain}
\abs{\partial_*U\cap X}
\ge\abs{[U]\cap X}+ct
\ge\abs V+ct.
\end{equation}
Since we remove exactly the $b+\abs V$ members of $\mathcal F_r\cup V$, the inequality $ct>b$ will prove the claim. 
We consider the following two cases according to the size of $V$.

\smallskip\noindent\textit{Case 1.}  $\abs V\ge12d/c$.
Using $a\ge\abs V$, the hypothesis on $t$, and \eqref{eq:top-shadow}, we obtain
\[
ct\ge\frac{ca}{2n}\ge\frac{c\abs V}{2n}\ge\frac{6d}{n}\ge2b>b.
\]

\smallskip\noindent\textit{Case 2.}  $\abs V<12d/c$.
Then $\abs U<(1+12/c)d$. Since $[U]\subseteq\partial^*(\partial_*U)$ and each shadow operation increases size by at most a factor of $n$,
\[
a\le n^2\abs U\le(1+12/c)n^3 2^{(1-\eta)n}.
\]
The assumption $2r-3\ge n$ allows us to regard $[U]$ as a family in $\binom{[2r-3]}{r-1}$, without changing its lower shadow. 
Also, $\binom{2r-3}{r-1}\ge2^{2r-3}/(2r-2)\ge2^n/(2n)$.
Together with the bound on $a$, this implies $\log\bigl(\binom{2r-3}{r-1}/a\bigr)\ge\eta n\log2/2$ for sufficiently large $n$. Theorem \ref{thm:log-expansion} therefore implies
\[
t\ge\frac{a}{r-1}\log\frac{\binom{2r-3}{r-1}}a
\ge\frac{\eta\log2}{2}a
\ge\frac{\eta\log2}{2}d
\ge\frac{\eta n\log2}{6}b.
\]
Thus $ct>b$ for sufficiently large $n$. In either case, \eqref{eq:two-layer-gain} shows that the antichain in \eqref{eq:two-layer-replacement} is larger than $\mathcal F$, as required.
\end{proof}

We now use Claim \ref{clm:two-layer-replacement} to determine which layers can meet $\mathcal F$.

\begin{claim}\label{clm:individual-middle-layer}
For every maximum antichain $\mathcal F$ in $X$, there exists $k\in\{\lfloor n/2\rfloor,\lceil n/2\rceil\}$ such that $\mathcal F\subseteq\mathcal L_{k-1}\cup\mathcal L_k\cup\mathcal L_{k+1}$, and every 2-linked component of each of $\mathcal F\cap\mathcal L_{k-1}$ and $\mathcal F\cap\mathcal L_{k+1}$ is a defect of size less than $\ell$.
\end{claim}

\begin{proof}
Suppose that the highest occupied layer has index $r\ge\lceil n/2\rceil+2$, and form $D,U,V,a,t$ as above. 
Layer $r-1$ lies strictly above the middle layers. 
By the observation following the definition of $U$, every component of $[U]$ has size at least $r\ge\ell$, so it satisfies the hypotheses of Lemma \ref{lem:all-layers}. Incidence counting between $[U]$ and its lower shadow gives
\[
t\ge\left(\frac{r-1}{n-r+2}-1\right)a\ge\frac an.
\]
Moreover, $2r-3\ge n$. All hypotheses of Claim \ref{clm:two-layer-replacement} are therefore satisfied, and its conclusion contradicts the choice of $\mathcal F$ as a maximum antichain. By complementation, the lowest occupied layer has index at least $\lfloor n/2\rfloor-1$. Hence
\[
\mathcal F\subseteq\bigcup_{j=\lfloor n/2\rfloor-1}^{\lceil n/2\rceil+1}\mathcal L_j.
\]
When $n$ is even, these are three consecutive layers. Claim \ref{clm:extreme-defects} and its complementary assertion identify the components in the two outer layers as defects of size less than $\ell$, proving the claim in this case.

Suppose now that $n=2k-1$. The four possible layers are $k-2,k-1,k,k+1$. To exclude one of the outer layers, we compare the closures in the two middle layers. There is no edge between $[\mathcal F_k]$ and $[\mathcal F_{k-1}]$ in the middle inclusion graph. Indeed, an edge from $u\in[\mathcal F_k]$ to $v\in[\mathcal F_{k-1}]$ would first imply that $v$ is adjacent to some $u'\in\mathcal F_k$, and then that $u'$ is adjacent to some $v'\in\mathcal F_{k-1}$, contradicting the antichain property. Regularity of the middle graph implies that every family has at least as many neighbors as members. Consequently,
\[
\abs{[\mathcal F_k]}+\abs{[\mathcal F_{k-1}]}\le\binom nk.
\]
For this fixed antichain, taking complements if necessary, we may assume $\abs{[\mathcal F_k]}\le\frac12\binom nk$.

Suppose that $\mathcal F_{k+1}\ne\varnothing$, and use the construction above with $r=k+1$. 
To apply Claim \ref{clm:two-layer-replacement}, we first verify that $a=\abs{[U]}\le\frac35\binom nk$. If $u\in[U]\setminus[V]$, some lower neighbor of $u$ lies outside $\partial_*V$. Since $\partial_*U=\partial_*D\cup\partial_*V$, this neighbor belongs to $\partial_*D$. Thus $[U]\subseteq[V]\cup\partial^*(\partial_*D)$. Using $[V]\subseteq[\mathcal F_k]$ and \eqref{eq:top-shadow}, we obtain
\[
a\le\abs{[\mathcal F_k]}+n^2d
\le\frac12\binom nk+n^3 2^{(1-\eta)n}
\le\frac35\binom nk,
\]
where the last inequality follows from $\binom nk\ge2^n/(n+1)$. Every component of $[U]$ has size at least $r\ge\ell$ and at most $a$, so it satisfies the hypotheses of Lemma \ref{lem:all-layers}. Theorem \ref{thm:log-expansion} also implies
\[
t\ge\frac ak\log\frac{\binom nk}{a}
\ge\frac{\log(5/3)}k a
>\frac{a}{2k}\ge\frac{a}{2n}.
\]
Together with $2r-3=n$, these estimates verify the hypotheses of Claim \ref{clm:two-layer-replacement}. Its conclusion contradicts the choice of $\mathcal F$ as a maximum antichain. Hence $\mathcal F_{k+1}=\varnothing$.

The remaining layers are $k-2,k-1,k$. If $\mathcal F_k$ is nonempty, the conclusion of Claim \ref{clm:extreme-defects} follows from $\abs{[\mathcal F_k]}\le\frac12\binom nk$. The same conclusion holds for $\mathcal F_{k-2}$ by complementation when that family is nonempty. Thus the two outer layers consist of defects of size less than $\ell$, and $\mathcal F$ has the required form with central layer $k-1$. Reversing the complementation, if used, proves the claim.
\end{proof}

The preceding claim proves Theorem \ref{thm:structure} when $n$ is even: on $\mathcal E$, the unique middle layer $\mathcal L_{n/2}$ works for every maximum antichain, and $\Prob(\mathcal E)=1-o(1)$.
For the rest of the proof, we assume that $n=2k-1$. 
It remains to prove that the same middle layer works for all maximum antichains. 
We fix the labels $k-1$ and $k$ independently of any antichain and return to the random sample $X$ without conditioning on $\mathcal E$.

For $j\in\{k-1,k\}$ and $Y\subseteq\B_n$, let $W_j(Y)$ be the maximum size of an antichain in $Y$ contained in $\mathcal L_{j-1}\cup\mathcal L_j\cup\mathcal L_{j+1}$ whose 2-linked components in the two outer layers are defects of size less than $\ell$, 
where the defect condition is $A\subseteq Y$ and $\abs{\partial A\cap Y}\le\abs A$. 
The maximum is over a nonempty finite collection, since $Y\cap\mathcal L_j$ satisfies these conditions. 
By Claim \ref{clm:individual-middle-layer}, on $\mathcal E$ every maximum antichain is admissible for at least one of these two quantities. It therefore suffices to prove that $W_{k-1}(X)\ne W_k(X)$ with high probability.

We prove this by revealing $X$ in two steps, leaving the choices in a fixed subfamily of $\mathcal L_k$ until the second step. Let $m=\lfloor2^{\eta n}\rfloor$. Fix, before choosing $X$, a family $R\subseteq\mathcal L_k$ of size $m$ whose members have pairwise disjoint lower neighborhoods. The graph joining pairs with a common lower neighbor has maximum degree at most $n^2$. Successively choosing a vertex and deleting it together with its neighbors produces a family of size at least
\[
\frac{\binom nk}{n^2+1}
\ge\frac{2^n}{(n+1)(n^2+1)}>m.
\]
Distinct members of $R$ also have no common upper neighbor, since two $k$-subsets of a $(k+1)$-set share a $(k-1)$-subset. Thus each member of $\partial_*R\cup\partial^*R$ has at most one neighbor in $R$.

We now reveal $X_0=X\setminus R$. 
Let $\mathcal G$ be the event that every member of $R$ has at least $\ell$ lower neighbors in $X_0$, and every member of $\partial_*R\cup\partial^*R$ has at least $\ell$ neighbors in $X_0\cap\mathcal L_k$. 
There are at most $(n+1)m$ neighbor counts to check. Each is a binomial variable with at least $k-1$ and at most $n$ trials: a vertex of $R$ has $k$ lower neighbors, a vertex of $\partial_*R$ has $k$ upper neighbors, and a vertex of $\partial^*R$ has $k+1$ lower neighbors, of which at most one belongs to $R$. The counts need not be independent of one another. For any one count $Z$ with $s$ trials, the binomial formula gives
\[
\Prob(Z<\ell)
=\sum_{i=0}^{\ell-1}\binom si p^i q^{s-i}
\le Cn^{\ell-1}q^{k-\ell},
\]
where $C=C(p,\ell)$. Since $m\le q^{-n/4}$ by the choice of $\eta$, we deduce
\[
\Prob(\mathcal G^c)\le Cn^\ell m q^{k-\ell}
\le Cn^\ell q^{n/4+1/2-\ell}=o(1).
\]
Since $\mathcal G$ depends only on $X_0$, we can determine whether it holds before revealing $X\cap R$.

\begin{claim}\label{clm:common-layer-values}
On $\mathcal G$, for every choice of $X\cap R$,
\begin{equation}\label{eq:common-layer-values}
W_{k-1}(X)=W_{k-1}(X_0)\quad \text{and} \quad
W_k(X)=W_k(X_0)+\abs{X\cap R}.
\end{equation}
\end{claim}

\begin{proof}
We first prove that adding vertices of $R$ leaves the allowed defects in layers $k-2,k-1,k,k+1$ unchanged. 
A defect of size less than $\ell$ in layer $k$ cannot contain a member of $R$, 
because that vertex alone has at least $\ell$ lower neighbors in $X_0$. 
Defects avoiding $R$ in this layer, and all defects in layer $k-2$, depend only on $X_0$. 
Similarly, a defect of size less than $\ell$ in layer $k-1$ or $k+1$ cannot contain a neighbor of $R$, because that member already has at least $\ell$ neighbors in $X_0\cap\mathcal L_k$. 
Every family in these layers that avoids the neighbors of $R$ has its shadow disjoint from $R$, so adding vertices of $R$ does not affect whether that family is a defect.

An antichain admissible for $W_{k-1}(X)$ therefore avoids $R$, since its members in layer $k$ belong to small defects. Since the allowed defects are unchanged, the admissible antichains for $W_{k-1}(X)$ and $W_{k-1}(X_0)$ are identical. This proves the first equality.

For central layer $k$, the defects in the two outer layers contain no vertex comparable with a member of $R$, since these layers are adjacent to $\mathcal L_k$. Hence every antichain admissible for $W_k(X_0)$ remains an antichain after all members of $X\cap R$ are added, with its outer components unchanged. Conversely, deleting $X\cap R$ from any antichain admissible for $W_k(X)$ leaves one admissible for $W_k(X_0)$. The two operations establish the two inequalities needed for the second equality.
\end{proof}

Conditional on $X_0$, the values $W_{k-1}(X_0)$ and $W_k(X_0)$ are fixed, whereas $\abs{X\cap R}$ has distribution $\operatorname{Bin}(m,p)$. On $\mathcal G$, it follows from \eqref{eq:common-layer-values} that equality of $W_{k-1}(X)$ and $W_k(X)$ requires this binomial variable to take one prescribed integer value. Applying Lemma \ref{lem:binomial-atoms} conditionally on $X_0$ and then averaging, we obtain
\[
\Prob\bigl(\mathcal G\text{ and }W_{k-1}(X)=W_k(X)\bigr)
\le C_p m^{-1/2}=o(1).
\]
On $\mathcal E$, every maximum antichain is admissible for at least one of $W_{k-1}(X)$ and $W_k(X)$. If these values differ, only the larger value equals the width of $X$, so every maximum antichain satisfies the required conditions with that same central layer. Combining this observation with the bounds for the exceptional events, we find that the total failure probability is at most
\[
\Prob(\mathcal E^c)+\Prob(\mathcal G^c)+C_p m^{-1/2}=o(1),
\]
which completes the proof.
\end{proof}

\section{Families containing no long chain}\label{sec:chains}

A bipartite graph with nonempty parts $U,V$ has the \emph{normalized matching property} if $\abs{N(A)}/\abs{V}\ge\abs{A}/\abs{U}$ for every $A\subseteq U$. As shown below, this property allows us to choose a random edge whose endpoint in each part is uniformly distributed. For a fixed integer $h\ge1$, define
\[
I_h(n)=\{j\in\{0,\ldots,n\}:\lfloor n/2\rfloor-h\le j\le\lceil n/2\rceil+h\}.
\]

The following theorem establishes normalized matching in a fixed interval of layers about the middle. Together with the localization result of Balogh and Krueger \cite[Section 7]{BK}, it will imply Theorem \ref{thm:chain-free}. Throughout the rest of the paper, we use the notation $X_j=X\cap\mathcal L_j$ for $X\subseteq\B_n$.

\begin{theorem}\label{thm:normal-matching}
Fix an integer $h\ge1$ and $p\in(3/4,1)$, and let $X=(\B_n)_p$. With high probability, all $X_j$ with $j\in I_h(n)$ are nonempty, and for every $j,j+1\in I_h(n)$ and every $A\subseteq X_j$,
\[
\frac{\abs{\partial^*A\cap X_{j+1}}}{\abs{X_{j+1}}}\ge\frac{\abs A}{\abs{X_j}}.
\]
\end{theorem}

We defer the proof of Theorem \ref{thm:normal-matching} to Section \ref{sec:normal-proof} and deduce Theorem \ref{thm:chain-free} here. The following lemma relates normalized matching to the size of a family containing no long chain.

\begin{lemma}\label{lem:normalized-lym}
Let $0\le a\le b\le n$ and $r\ge1$ be integers, and let $Y_j\subseteq\mathcal L_j$ be nonempty for every $a\le j\le b$. Suppose that the inclusion graph between $Y_j$ and $Y_{j+1}$ satisfies normalized matching for every $a\le j<b$. If $\mathcal F\subseteq\bigcup_{j=a}^bY_j$ contains no chain of $r+1$ distinct sets, then
\[
\sum_{j=a}^b\frac{\abs{\mathcal F\cap Y_j}}{\abs{Y_j}}\le r.
\]
\end{lemma}

\begin{proof}
For each $a\le j<b$, consider the inclusion graph between $Y_j$ and $Y_{j+1}$, and let $u=\abs{Y_j}$ and $v=\abs{Y_{j+1}}$. 
Let $H$ be the auxiliary bipartite graph obtained by replacing each vertex of $Y_j$ by $v$ copies and each vertex of $Y_{j+1}$ by $u$ copies. 
A copy of $x\in Y_j$ is adjacent to a copy of $y\in Y_{j+1}$ exactly when $x\subsetneq y$. Both parts of $H$ have size $uv$. 
For any collection $S$ of copies in the first part, let $A\subseteq Y_j$ consist of the original vertices represented in $S$. 
By the construction of $H$ and normalized matching, we have
\[
\abs{N_H(S)}=u\abs{N(A)}\ge v\abs{A}\ge\abs{S}.
\]
Thus $H$ satisfies the condition in Theorem \ref{thm:hall}. 
Since its parts have the same size, $H$ has a matching meeting every vertex.

Choose one of the $uv$ edges of this matching uniformly and project its endpoints to the original layers. Each vertex of $Y_j$ has $v$ copies, each incident with exactly one matching edge, so its probability of being the first endpoint is $v/(uv)=1/u$. Similarly, each vertex of $Y_{j+1}$ is the second endpoint with probability $u/(uv)=1/v$. Let $\pi_j(x,y)$ be the probability that the projected edge is $(x,y)$. Thus $\pi_j(x,y)=0$ unless $x\subsetneq y$, and its marginals satisfy $\sum_{y\in Y_{j+1}}\pi_j(x,y)=1/\abs{Y_j}$ and $\sum_{x\in Y_j}\pi_j(x,y)=1/\abs{Y_{j+1}}$.

Choose $Z_a$ uniformly from $Y_a$. For each $a\le j<b$, having chosen $Z_j=x$, choose $Z_{j+1}\in Y_{j+1}$ using the conditional distribution obtained from $\pi_j$, independently of the earlier choices given $Z_j$. Since the first marginal of $\pi_j$ is uniform on $Y_j$, this means
\[
\Prob(Z_{j+1}=y\mid Z_j=x)
=\frac{\pi_j(x,y)}{\sum_{y'\in Y_{j+1}}\pi_j(x,y')}
=\abs{Y_j}\pi_j(x,y).
\]
For every $x\in Y_j$, these probabilities are nonnegative and sum to $\abs{Y_j}\sum_{y\in Y_{j+1}}\pi_j(x,y)=1$. Thus the rule defines a probability distribution on $Y_{j+1}$. Since $\pi_j(x,y)=0$ unless $x\subsetneq y$, every step satisfies $Z_j\subsetneq Z_{j+1}$.

The uniform marginals of the distributions $\pi_j$ imply that $Z_j$ is uniform in $Y_j$ for every $j$. Indeed, this holds for $j=a$ by the choice of $Z_a$. Suppose it holds for some $a\le j<b$. For every $y\in Y_{j+1}$, the law of total probability yields
\[
\begin{aligned}
\mathbb P(Z_{j+1}=y)
&=\sum_{x\in Y_j}\mathbb P(Z_j=x)\mathbb P(Z_{j+1}=y\mid Z_j=x)
=\sum_{x\in Y_j}\frac1{\abs{Y_j}}\abs{Y_j}\pi_j(x,y)\\
&=\sum_{x\in Y_j}\pi_j(x,y)
=\frac1{\abs{Y_{j+1}}},
\end{aligned}
\]
where the last equality follows from the second marginal of $\pi_j$. This proves the induction step. We have therefore constructed a random chain $Z_a\subsetneq\cdots\subsetneq Z_b$ with $Z_j$ uniform in $Y_j$ for every $j$.

Since $\mathcal F$ contains no chain of $r+1$ distinct sets, the chain contains at most $r$ members of $\mathcal F$. Taking expectations and using the uniform distribution in each layer, we obtain
\[
\begin{aligned}
\sum_{j=a}^b\frac{\abs{\mathcal F\cap Y_j}}{\abs{Y_j}}
&=\sum_{j=a}^b\sum_{x\in\mathcal F\cap Y_j}\Prob(Z_j=x)
=\sum_{j=a}^b\Prob(Z_j\in\mathcal F)\\
&=\sum_{j=a}^b\mathbb E\left[\mathbf 1_{\{Z_j\in\mathcal F\}}\right]
=\mathbb E\left[\sum_{j=a}^b\mathbf 1_{\{Z_j\in\mathcal F\}}\right]\\
&=\mathbb E\bigl[\abs{\mathcal F\cap\{Z_a,\ldots,Z_b\}}\bigr]
\le r.
\end{aligned}
\]
This proves the lemma.
\end{proof}

We use the following consequence of the localization result that Balogh and Krueger \cite{BK} stated in the discussion following Conjecture 3.
Their bounds use $2\ell-3$ middle layers when $n$ is even and $2\ell-4$ middle layers when $n$ is odd. 
For $\ell\ge3$, each of these intervals is contained in the interval indexed by $I_\ell(n)$.

\begin{proposition}[Balogh and Krueger, {\cite[Section 7]{BK}}]\label{prop:localization}
Fix an integer $\ell\ge3$ and $p\in(3/4,1)$, and let $X=(\B_n)_p$. With high probability, every maximum subfamily of $X$ containing no $\ell$-chain is contained in $\bigcup_{j\in I_\ell(n)}X_j$.
\end{proposition}

\begin{proof}[\textbf{Proof of Theorem \ref{thm:chain-free} using Theorem \ref{thm:normal-matching}}]
The case $p=1$ is Erd\H{o}s's theorem \cite{Erdos}. We may therefore assume $p\in(3/4,1)$. By Proposition \ref{prop:localization} when $\ell\ge3$, and by Theorem \ref{thm:BK-sperner} when $\ell=2$, with high probability every maximum family containing no $\ell$-chain is contained in $\bigcup_{j\in I_\ell(n)}X_j$.

The comparison of the sizes of these layers will determine which of them belong to a maximum family.

\begin{claim}\label{clm:layer-distance}
With high probability, $\abs{X_i}>\abs{X_j}$ whenever $i,j\in I_\ell(n)$ satisfy $\abs{i-n/2}<\abs{j-n/2}$.
\end{claim}

\begin{proof}
Since $\ell$ is fixed, the consecutive ratios $\binom{n}{t+1}/\binom{n}{t}=(n-t)/(t+1)$ imply that $\binom{n}{j}/\binom{n}{\lfloor n/2\rfloor}\to1$ for $j\in I_\ell(n)$. In particular, $\binom{n}{j}\ge\frac12\binom{n}{\lfloor n/2\rfloor}$ for all such $j$ when $n$ is sufficiently large. Suppose that $\abs{i-n/2}<\abs{j-n/2}$. By symmetry of the binomial coefficients, we may assume $j<i\le\lfloor n/2\rfloor$. Therefore,
\[
\binom{n}{i}-\binom{n}{j}
\ge\binom{n}{j+1}-\binom{n}{j}
=\binom{n}{j}\frac{n-2j-1}{j+1}
\ge\frac1n\binom{n}{j}
\ge\frac1{2n}\binom{n}{\lfloor n/2\rfloor},
\]
where $n-2j-1\ge1$ because $j\le\lfloor n/2\rfloor-1$.

For each $j\in I_\ell(n)$, the random variable $\abs{X_j}$ has distribution $\operatorname{Bin}(\binom{n}{j},p)$. By Theorem \ref{thm:chernoff} with $\delta=1/(pn^2)$, for sufficiently large $n$ we have
\[
\Prob\left(\left|\abs{X_j}-p\binom{n}{j}\right|>\frac1{n^2}\binom{n}{j}\right)
\le2\exp\left(-\frac1{3pn^4}\binom{n}{j}\right)
=o(1).
\]
Since $I_\ell(n)$ contains a bounded number of indices, with high probability we have
\[
\left|\abs{X_j}-p\binom{n}{j}\right|\le\frac1{n^2}\binom{n}{j}
\qquad\text{for every }j\in I_\ell(n).
\]
Combining this estimate with the preceding comparison of binomial coefficients, whenever $\abs{i-n/2}<\abs{j-n/2}$ we obtain
\[
\abs{X_i}-\abs{X_j}
\ge p\left(\binom{n}{i}-\binom{n}{j}\right)
-\frac1{n^2}\left(\binom{n}{i}+\binom{n}{j}\right)
\ge\left(\frac{p}{2n}-\frac2{n^2}\right)\binom{n}{\lfloor n/2\rfloor}
>0
\]
for sufficiently large $n$, proving the claim.
\end{proof}

\begin{claim}
With high probability, the families $X_j$ with $j\in I_\ell(n)$ have pairwise distinct sizes, and the $\ell-1$ largest of them have consecutive indices.
\end{claim}

\begin{proof}
Claim \ref{clm:layer-distance} already orders layers at different distances from the middle. We therefore compare the sizes of distinct symmetric layers. For $j\ne n-j$, the random variables $\abs{X_j}$ and $\abs{X_{n-j}}$ are independent and both have distribution $\operatorname{Bin}(\binom{n}{j},p)$. Hence Lemma \ref{lem:binomial-atoms}, applied to the largest point probability of $\abs{X_j}$, implies
\[
\begin{aligned}
\Prob\bigl(\abs{X_j}=\abs{X_{n-j}}\bigr)
=\sum_z\Prob(\abs{X_j}=z)\Prob(\abs{X_{n-j}}=z)
\le\max_z\Prob(\abs{X_j}=z)
\le C_p\binom nj^{-1/2}
=o(1).
\end{aligned}
\]
There are only a bounded number of symmetric pairs in $I_\ell(n)$, so the probability of any tie is $o(1)$. Together with Claim \ref{clm:layer-distance}, this shows that, with high probability, all these layer sizes are distinct and layers closer to the middle are larger.

On this event, the $\ell-1$ largest layers must have consecutive indices. Otherwise, some unselected layer $X_k$ lies between two selected layers $X_i$ and $X_j$, where $i<k<j$. Since $\abs{k-n/2}<\max\{\abs{i-n/2},\abs{j-n/2}\}$, Claim \ref{clm:layer-distance} implies that $X_k$ is larger than at least one of these selected layers, a contradiction.
\end{proof}

The localization event, the events in the two claims, and the event in Theorem \ref{thm:normal-matching} hold together with high probability. Fix a realization in their intersection. List the numbers $\abs{X_j}$ with $j\in I_\ell(n)$ in decreasing order as $N_1>\cdots>N_s$. Let $\mathcal F$ be any maximum family containing no $\ell$-chain, and let $z_i$ be the proportion of the layer of size $N_i$ belonging to $\mathcal F$. By localization and Lemma \ref{lem:normalized-lym}, we have $0\le z_i\le1$ and $\sum_{i=1}^s z_i\le\ell-1$. Consequently,
\[
\abs{\mathcal F}
=\sum_{i=1}^sN_i z_i
\le N_{\ell-1}\sum_{i=1}^s z_i
+\sum_{i=1}^{\ell-2}(N_i-N_{\ell-1})z_i
\le(\ell-1)N_{\ell-1}
+\sum_{i=1}^{\ell-2}(N_i-N_{\ell-1})
=\sum_{i=1}^{\ell-1}N_i.
\]
The family consisting of all members of the $\ell-1$ largest layers contains no $\ell$-chain and attains this bound. These layers have consecutive indices by the preceding claim. Conversely, the union of the chosen sets in any $\ell-1$ consecutive layers contains no $\ell$-chain, so no other such interval has a larger total size. This proves the asserted formula.

To prove uniqueness, observe that equality in the first inequality forces $z_i=0$ for $i\ge\ell$, while equality in the second forces $\sum_{i=1}^s z_i=\ell-1$ and $z_i=1$ for $i\le\ell-2$. It follows that $z_{\ell-1}=1$ as well. Thus every maximum family consists of all members of the $\ell-1$ largest layers.
\end{proof}

\section{Proof of Theorem \ref{thm:normal-matching}}\label{sec:normal-proof}

We first work in the middle inclusion graph $M$.

\begin{lemma}\label{lem:exponential-expansion}
Fix $p\in(3/4,1)$. Let $X=V(M)_p$. There are constants $c_0,b>0$ such that, for all sufficiently large $k$, with probability at least $1-e^{-bk}$, every nonempty closed, 2-linked family $A$ in either part of $M$ with $\abs{N(A)}-\abs{A}\ge\abs{A}/(2k)$ satisfies
\[
\abs{N(A)\cap X}-\abs{A\cap X}\ge c_0\bigl(\abs{N(A)}-\abs{A}\bigr).
\]
\end{lemma}

\begin{proof}
For families $A\subseteq L_k$ in the statement with $\abs{A}>(\log k)^8$, the proof of Theorem \ref{thm:main} establishes the required expansion with constant $p^3/256$. 
Its failure probability is bounded in \eqref{eq:large-failure}, where $\varepsilon=p^3/1024$ and $T=\lceil k(\log k)^7\rceil$. 
The first term in the final bound is $e^{-(1/\varepsilon-\log4)k}$, and the second is at most $(1-e^{-\varepsilon})^{-1}e^{-\varepsilon k(\log k)^7}$. Since $p$ is fixed and $1/\varepsilon>\log4$, the total failure probability is $e^{-\Omega(k)}$.

For families with $1\le\abs{A}\le(\log k)^8$, an exponential bound on the failure probability follows from a direct count. Let $q=1-p$. Since $q<1/4$, we can choose constants $s,\rho>0$ such that $q+pe^{-s}<e^{-\log4-3\rho}$, and then choose $\delta>0$ with $s\delta\le\rho$. If $a=\abs{A}\le(\log k)^8$ and $g=\abs{N(A)}$, the fact that two distinct vertices in one part of $M$ have at most one common neighbor implies $ka-\binom{a}{2}\le g\le ka$. Thus, uniformly over these values of $a$, we have $g\ge(1-o(1))ka$. For each fixed family $A$, let $Z=\abs{N(A)\cap X}$, which has distribution $\operatorname{Bin}(g,p)$, so independence gives $\mathbb E[e^{-sZ}]=(q+pe^{-s})^g$. For all sufficiently large $k$, Markov's inequality applied to $e^{-sZ}$ yields
\[
\begin{aligned}
\Prob(Z\le\delta ka)
&=\Prob\bigl(e^{-sZ}\ge e^{-s\delta ka}\bigr)
\le e^{s\delta ka}\mathbb E[e^{-sZ}]
=e^{s\delta ka}(q+pe^{-s})^g
\le e^{-(\log4+\rho)ka}.
\end{aligned}
\]

Consider the graph on $L_k$ in which two distinct vertices are adjacent when they have a common neighbor in $M$. Each vertex has $k$ neighbors in $M$, each of which has $k-1$ other neighbors in $L_k$. Thus this graph has maximum degree at most $k(k-1)\le k^2$. Every 2-linked family is connected in this graph and therefore admits an ordering in which each vertex after the first has an earlier neighbor. The first vertex has $\binom{2k-1}{k}$ possible choices, and, once the first $i-1$ vertices have been chosen, the next vertex has at most $(i-1)k^2$ possible choices. Since every such family admits at least one of these orderings, the number of 2-linked families of size $a$ is at most
\[
\binom{2k-1}{k}\prod_{i=2}^a(i-1)k^2
=\binom{2k-1}{k}(a-1)!k^{2(a-1)}
\le4^k(ak^2)^{a-1}.
\]
Combining this count with the probability estimate above and using $\log(ak^2)=O(\log k)$ uniformly for $1\le a\le(\log k)^8$, we find that the total failure probability is at most
\[
\sum_{a=1}^{\lfloor(\log k)^8\rfloor}4^k(ak^2)^{a-1}e^{-(\log4+\rho)ka}
\le\sum_{a\ge1}e^{-\rho ka/2}=e^{-\Omega(k)}.
\]

Outside this exceptional event, every such family satisfies $\abs{N(A)\cap X}\ge\delta ka$. Since $\abs{A\cap X}\le a$ and $g=\abs{N(A)}\le ka$, for $k\ge2/\delta$ we obtain
\[
\abs{N(A)\cap X}-\abs{A\cap X}
\ge\delta ka-a
\ge\frac{\delta ka}{2}
\ge\frac{\delta}{2}(g-a).
\]
Together with the bound for larger families, this proves the assertion in $L_k$ with $c_0=\min\{\delta/2,p^3/256\}$ and failure probability $e^{-\Omega(k)}$. By complementation, the same conclusion holds in $L_{k-1}$. The sum of the two failure probabilities is still $e^{-\Omega(k)}$, proving the lemma.
\end{proof}

The following lemma shows that the expansion estimate is strong enough to imply normalized matching even when the two parts have different sizes. All neighborhoods and closures in its statement and proof are taken in the full graph $M$.

\begin{lemma}\label{lem:balanced-normal}
Fix $p\in(3/4,1)$. There are constants $\gamma,b>0$ such that the following holds for all sufficiently large $k$. Let $U=X\cap L_{k-1}$, $V=X\cap L_k$, $u=\abs{U}$, and $v=\abs{V}$, where $X=V(M)_p$. With probability at least $1-e^{-bk}$, we have $u,v>0$ and, for every $A\subseteq U$,
\begin{equation}\label{eq:balanced-normal}
\abs{N(A)\cap V}-\frac{v}{u}\abs{A}\ge\frac{\gamma}{k}\min\{\abs{A},u-\abs{A}\}.
\end{equation}
\end{lemma}

\begin{proof}
Let $c_0$ be the constant in Lemma \ref{lem:exponential-expansion}, decreased if necessary to ensure $c_0\le1$. Suppose that the event in that lemma holds, and consider a closed family $C$ in either part with $\abs{C}\le\frac12\binom{2k-1}{k}$. Every 2-linked component $C'$ of $C$ is closed: any vertex whose neighborhood is contained in $N(C')$ belongs to $C=[C]$ and has a common neighbor with a member of $C'$. Moreover, distinct components have disjoint neighborhoods. For each nonempty component, Theorem \ref{thm:log-expansion}, with complementation when necessary, implies
\[
\abs{N(C')}-\abs{C'}
\ge\frac{\abs{C'}}{k}\log\frac{\binom{2k-1}k}{\abs{C'}}
\ge\frac{\log2}{k}\abs{C'}
\ge\frac{\abs{C'}}{2k}.
\]
Applying Lemma \ref{lem:exponential-expansion} to these components and summing, we obtain
\begin{equation}\label{eq:half-part-expansion}
\abs{N(C)\cap X}-\abs{C\cap X}
\ge\frac{c_0}{2k}\abs{C}.
\end{equation}
This also holds when $C$ is empty.

To compare the two parts, note that both $\abs{U}$ and $\abs{V}$ have distribution $\operatorname{Bin}(\binom{2k-1}{k},p)$. Theorem \ref{thm:chernoff}, applied with relative deviation $c_0/(32k)$, implies that, except with probability $e^{-\Omega(\binom{2k-1}{k}/k^2)}$, both are positive and
\[
\left|\frac{\abs V}{\abs U}-1\right|\le\frac{c_0}{8k}.
\]
Assume henceforth that both the expansion event and this concentration event hold.

Fix $A\subseteq U$ and let $C=[A]$. Then $A\subseteq C\cap X$ and $N(C)=N(A)$. We distinguish two cases according to the size of $C$.

\medskip
\noindent\textit{Case 1.} $\abs{C}\le\frac12\binom{2k-1}{k}$.
\medskip

Since $N(C)=N(A)$ and $A\subseteq C\cap X$, inequality \eqref{eq:half-part-expansion} implies
\[
\abs{N(A)\cap V}-\abs{A}
\ge\abs{N(C)\cap X}-\abs{C\cap X}
\ge\frac{c_0}{2k}\abs{C}.
\]
Using the bound on $\abs{V}/\abs{U}$, we obtain
\[
\abs{N(A)\cap V}-\frac{\abs V}{\abs U}\abs{A}
\ge\frac{c_0}{2k}\abs{C}-\frac{c_0}{8k}\abs{A}
\ge\frac{3c_0}{8k}\abs{A}.
\]

\medskip
\noindent\textit{Case 2.} $\abs{C}>\frac12\binom{2k-1}{k}$.
\medskip

Let $D=L_k\setminus N(C)$. Since $M$ is $k$-regular, counting edges from $C$ shows that $\abs{N(C)}\ge\abs{C}$, and hence $\abs{D}<\frac12\binom{2k-1}{k}$. Also, $N(D)\cap C=\varnothing$, while every vertex outside $D$ has a neighbor in $C$ and therefore cannot belong to $[D]$. Thus $D$ is closed.

Since $A\subseteq C$, we have $N(D)\cap X\subseteq U\setminus A$. Also, $D\cap X=V\setminus N(A)$. Since $D$ is closed and has size less than half of $L_k$, inequality \eqref{eq:half-part-expansion} applies to $D$ and yields
\[
\abs{U}-\abs{A}
\ge\abs{N(D)\cap X}
\ge\abs{D\cap X}+\frac{c_0}{2k}\abs{D}
\ge\left(1+\frac{c_0}{2k}\right)
\bigl(\abs{V}-\abs{N(A)\cap V}\bigr).
\]
It follows that
\[
\begin{aligned}
\abs{N(A)\cap V}-\frac{\abs V}{\abs U}\abs{A}
&=\frac{\abs V}{\abs U}(\abs{U}-\abs{A})
-\bigl(\abs{V}-\abs{N(A)\cap V}\bigr)\\
&\ge\left(\frac{\abs V}{\abs U}
-\frac1{1+c_0/(2k)}\right)(\abs{U}-\abs{A})\\
&\ge\frac{c_0}{8k}(\abs{U}-\abs{A}),
\end{aligned}
\]
where the last inequality uses $\abs{V}/\abs{U}\ge1-c_0/(8k)$ and $1-1/(1+c_0/(2k))\ge c_0/(4k)$.

\medskip
The two cases prove \eqref{eq:balanced-normal} with $\gamma=c_0/8$. The total failure probability is $e^{-\Omega(k)}$ by Lemma \ref{lem:exponential-expansion} and the concentration estimate above.
\end{proof}

\begin{proof}[\textbf{Proof of Theorem \ref{thm:normal-matching}}]
Fix $h$ and $p$ as in the theorem, and let $T=2h+2$ and $\epsilon_n=n^{-T-3}$. Normalized matching is symmetric between the two parts. Indeed, suppose that a bipartite graph with nonempty parts $U,V$ satisfies $\abs{N(A)}/\abs{V}\ge\abs{A}/\abs{U}$ for every $A\subseteq U$. For any $B\subseteq V$, let $A=U\setminus N(B)$. Then $N(A)\subseteq V\setminus B$, and hence
\[
1-\frac{\abs{N(B)}}{\abs U}
=\frac{\abs A}{\abs U}
\le\frac{\abs{N(A)}}{\abs V}
\le1-\frac{\abs B}{\abs V}.
\]
Rearranging proves normalized matching from $V$ to $U$. This symmetry will allow us to handle the layers above the middle by complementation. For adjacent indices $j,j+1\in I_h(n)$, we distinguish two cases.

\medskip
\noindent\textit{Case 1.} $j\le(n-1)/2$.
\medskip

For each pair in this case, let $t=n-2j-1$. 
Since $j\ge\lfloor n/2\rfloor-h$, we have $0\le t\le n-2\lfloor n/2\rfloor+2h-1\le T$. 
For each $S\in\binom{[n]}{t}$, consider the subcube $$\mathcal Q_S=\{F\subseteq[n]:F\cap S=\varnothing\}.$$ 
Ordered by inclusion, $\mathcal Q_S$ is isomorphic to $\B_{n-t}$. Its dimension is $n-t=2j+1$, so its middle two layers consist of its sets of sizes $j$ and $j+1$. Let $U_S=X_j\cap\mathcal Q_S$, $V_S=X_{j+1}\cap\mathcal Q_S$, $u_S=\abs{U_S}$, and $v_S=\abs{V_S}$. We use $N_{\mathcal Q_S}$ for the neighborhood in the inclusion graph between these two layers. Lemma \ref{lem:balanced-normal} and concentration of $u_S,v_S$ imply the following claim.

\begin{claim}\label{clm:normal-local}
There is a constant $c>0$, depending only on $p$, such that, with high probability, the following properties hold for every relevant pair $(j,S)$. We have $u_S,v_S>0$ and $\abs{v_S/u_S-1}\le\epsilon_n$, and every $A_S\subseteq U_S$ satisfies
\begin{equation}\label{eq:subcube-normal}
\abs{N_{\mathcal Q_S}(A_S)\cap V_S}
\ge\frac{v_S}{u_S}\abs{A_S}+\frac{c}{n}\min\{\abs{A_S},u_S-\abs{A_S}\}.
\end{equation}
\end{claim}

\begin{proof}
For each fixed pair $(j,S)$, both $u_S$ and $v_S$ have distribution $\operatorname{Bin}(\binom{2j+1}{j},p)$, with common mean $p\binom{2j+1}{j}=2^{n-O(\log n)}$. By Theorem \ref{thm:chernoff} with relative deviation $\epsilon_n/4$, except with probability at most $4\exp(-p\epsilon_n^2\binom{2j+1}{j}/48)$, both counts differ from their common mean by at most an $\epsilon_n/4$ proportion. They are then positive and satisfy
\[
\left|\frac{v_S}{u_S}-1\right|\le\frac{\epsilon_n/2}{1-\epsilon_n/4}\le\epsilon_n
\]
for sufficiently large $n$. Since $\epsilon_n^2\binom{2j+1}{j}=2^{n-O(\log n)}$, this failure probability is $e^{-\Omega(n)}$.

Lemma \ref{lem:balanced-normal}, applied with $k=j+1$ and $c=\gamma$, proves \eqref{eq:subcube-normal} with failure probability $e^{-\Omega(n)}$, since $j+1=\Theta(n)$ and $j+1\le n$. There are only a bounded number of relevant indices $j$ and at most $\binom{n}{t}\le n^T$ choices of $S$ for each $j$. The total failure probability is therefore at most $O(n^T)e^{-\Omega(n)}=o(1)$. No independence between different subcubes is needed.
\end{proof}

Fix a realization satisfying Claim \ref{clm:normal-local}, a pair $j,j+1$ in this case, and a family $A\subseteq X_j$. Let $U=X_j$, $V=X_{j+1}$, $u=\abs{U}$, $v=\abs{V}$, $a=\abs{A}$, $B=\partial^*A\cap V$, and $b=\abs{B}$. For each $S\in\binom{[n]}{t}$, let $a_S=\abs{A\cap U_S}$ and $b_S=\abs{B\cap V_S}$. All sums below range over these choices of $S$. A member $F\in U$ belongs to $\mathcal Q_S$ precisely when $S\subseteq[n]\setminus F$, so it belongs to exactly $\binom{n-j}{t}$ subcubes. Similarly, every member of $V$ belongs to exactly $\binom{n-j-1}{t}$ subcubes. Double counting yields
\begin{equation}\label{eq:subcube-counts}
\begin{aligned}
\sum_Sa_S&=\binom{n-j}{t} a,
&\quad \sum_Su_S&=\binom{n-j}{t} u,\\
\sum_Sb_S&=\binom{n-j-1}{t} b,
&\quad \text{and} \quad \sum_Sv_S&=\binom{n-j-1}{t} v.
\end{aligned}
\end{equation}
To compare the ratios in the subcubes with the ratio for the whole pair of layers, let $\theta_S=v_S/u_S$ and
\[
\bar\theta=\frac{\sum_Su_S\theta_S}{\sum_Su_S}
=\frac{\binom{n-j-1}t v}{\binom{n-j}t u}.
\]

The ratios $\theta_S$ are close to $1$. The following claim bounds the error caused by replacing each of them by their weighted average.

\begin{claim}\label{clm:normal-error}
We have
\[
\left|\sum_S(\theta_S-\bar\theta)a_S\right|
\le2\epsilon_n\binom{n-j}{t}\min\{a,u-a\}.
\]
\end{claim}

\begin{proof}
Since $\abs{\theta_S-1}\le\epsilon_n$ for every $S$, their weighted average satisfies $\abs{\bar\theta-1}\le\epsilon_n$, and hence $\abs{\theta_S-\bar\theta}\le2\epsilon_n$. By the triangle inequality and \eqref{eq:subcube-counts},
\[
\left|\sum_S(\theta_S-\bar\theta)a_S\right|
\le2\epsilon_n\sum_Sa_S
=2\epsilon_n\binom{n-j}{t} a.
\]
Since $\sum_S(\theta_S-\bar\theta)u_S=0$, we have $\sum_S(\theta_S-\bar\theta)a_S=-\sum_S(\theta_S-\bar\theta)(u_S-a_S)$. The same argument, using $u_S-a_S\ge0$, bounds this absolute value by $2\epsilon_n\sum_S(u_S-a_S)=2\epsilon_n\binom{n-j}{t}(u-a)$. Taking the smaller of the two bounds proves the claim.
\end{proof}

To compare this error with the additional terms in \eqref{eq:subcube-normal}, we use the following lower bound.

\begin{claim}\label{clm:normal-margin}
We have
\[
\sum_S\min\{a_S,u_S-a_S\}\ge\frac{t+1}{2}\min\{a,u-a\}.
\]
\end{claim}

\begin{proof}
For each $S$, the product $a_S(u_S-a_S)$ counts the pairs $(x,y)\in A\times(U\setminus A)$ contained in $\mathcal Q_S$. Such a pair belongs to $\mathcal Q_S$ precisely when $S\subseteq[n]\setminus(x\cup y)$. Since $\abs{x\cup y}\le2j$, there are at least $\binom{n-2j}{t}=t+1$ choices of $S$. Double counting therefore yields $\sum_Sa_S(u_S-a_S)\ge(t+1)a(u-a)$. Together with $0\le a_S\le u_S\le u$, this implies
\[
\sum_S\min\{a_S,u_S-a_S\}
\ge\sum_S\frac{a_S(u_S-a_S)}{u_S}
\ge\frac1u\sum_Sa_S(u_S-a_S)
\ge\frac{(t+1)a(u-a)}{u}.
\]
The last expression is at least $\frac{t+1}{2}\min\{a,u-a\}$ because $\max\{a,u-a\}\ge u/2$.
\end{proof}

Since $N_{\mathcal Q_S}(A\cap U_S)\cap V_S\subseteq B\cap V_S$, inequality \eqref{eq:subcube-normal} implies $b_S\ge\theta_Sa_S+(c/n)\min\{a_S,u_S-a_S\}$. Summing over $S$ and using \eqref{eq:subcube-counts} and Claims \ref{clm:normal-error} and \ref{clm:normal-margin}, we conclude that

\[
\begin{aligned}
\binom{n-j-1}{t}\left(b-\frac{v}{u} a\right)
&=\sum_Sb_S-\bar\theta\sum_Sa_S\\
&\ge\sum_S(\theta_S-\bar\theta)a_S+\frac{c}{n}\sum_S\min\{a_S,u_S-a_S\}\\
&\ge\left(\frac{c(t+1)}{2n}-2\epsilon_n\binom{n-j}{t}\right)\min\{a,u-a\}
\ge0.
\end{aligned}
\]
The last inequality holds for sufficiently large $n$, since $t+1\ge1$ and $2\epsilon_n\binom{n-j}{t}\le2n^{-3}$. Therefore $b/v\ge a/u$. Since the event in Claim \ref{clm:normal-local} holds simultaneously for all relevant pairs $(j,S)$ and all $A_S\subseteq U_S$, this proves all the required inequalities in this case.

\medskip
\noindent\textit{Case 2.} $j>(n-1)/2$.
\medskip

Complementation sends the layers with indices $j,j+1$ to those with indices $n-j-1,n-j$, where $n-j-1<(n-1)/2$. Both indices remain in $I_h(n)$ because this interval is invariant under $j\mapsto n-j$. Taking the complement of each member of $X$ produces a random family with the same distribution as $X$. Hence Case 1, followed by complementation, implies that, with high probability, normalized matching holds from $X_{j+1}$ to $X_j$ for every pair in this case. By the symmetry proved above, normalized matching also holds in the required direction.

\medskip
The sum of the failure probabilities in the two cases is $o(1)$. Thus, with high probability, all layers indexed by $I_h(n)$ are nonempty and every adjacent pair satisfies normalized matching. This completes the proof.
\end{proof}

\section*{Acknowledgements}
\noindent This research is supported by the National Key R\&D Program of China under grant number 2024YFA1013900,
the NSFC under grant number 12471327, and the China Postdoctoral Science Foundation under grant number 2026M793375.

\section*{Declaration on the use of AI}
The author(s) used ChatGPT (GPT-5.6) to assist with discussing proof strategies, checking proofs, improving the exposition, and exploring possible approaches to Conjecture \ref{conj:three-layers}. 
All mathematical arguments and conclusions included in the manuscript were carefully reviewed and independently verified by the author(s), who take full responsibility for the content of the work.

\end{document}